\documentclass{siamart251216}
\usepackage{amssymb,mathtools}
\usepackage{bm}
\usepackage{enumitem}
\usepackage{graphicx}
\usepackage{placeins}
\usepackage{booktabs}
\usepackage{array}
\usepackage{xcolor}

\usepackage{tikz}
\usetikzlibrary{arrows.meta, positioning, shapes.geometric, calc}
\definecolor{figblue}{RGB}{65,131,215}   %

\graphicspath{{figures/}}
\newcommand{\E}{\mathbb{E}}
\newcommand{\R}{\mathbb{R}}
\newcommand{\dd}{\,\mathrm{d}}

\newcommand{\psitrue}{\psi}

\newcommand{\vtrue}{{\bm v}}
\newcommand{\vhat}{\hat{\bm v}}

\newcommand{\scorehat}{\widehat{\nabla \log \rho}}

\newcommand{\x}{{\bm x}}

\newcommand{\z}{{\bm z}}
\newcommand{\X}{{\bm X}}
\renewcommand{\v}{{\bm v}}

\newsiamremark{remark}{Remark}
\title{A Variational Principle for Data-Driven Modeling of Gradient Flows: Learning Free Energies from Unpaired Particle Snapshots}

\author{Xiaofan Li\thanks{Department of Applied Mathematics, Illinois Institute of Technology, Chicago, IL 60616, USA (\email{lix@illinoistech.edu}).}
\and Qi Tang\thanks{School of Computational Science and Engineering, Georgia Institute of Technology, Atlanta, GA 30332, USA (\email{qtang@gatech.edu}).}
\and Yiwei Wang\thanks{Corresponding author. Department of Mathematics, University of California, Riverside, Riverside, CA 92521, USA (\email{yiweiw@ucr.edu}).}}

\begin{document}

\maketitle

\begin{abstract}
We develop a variational approach for data-driven modeling of gradient flows that learns unknown free energies from observations under a prescribed dissipation structure, with applications to learning continuum models from unpaired particle snapshots of microscopic dynamics. Our approach can be viewed as a dual formulation of
Onsager's variational principle, which determines the evolution rate from a given free energy and dissipation potential. The Fenchel--Young inequality provides a unified variational framework for both forward modeling and learning, leading to a loss function involving the free-energy change and the dual dissipation potential. The advantage of this formulation is to eliminate the need to reconstruct the evolution rate, enabling direct learning from snapshots. For Fokker--Planck-type dynamics, this leads to an energy--dissipation loss without velocity reconstruction and, through integration by parts, a score-free variant that further eliminates density and score estimation. We analyze the population and finite-sample properties of these loss functions, including identifiability,
estimation errors, and lower bounds
of the empirical losses. Numerical experiments on external potentials and McKean--Vlasov interactions illustrate their effectiveness and the trade-offs between different loss formulations. Finally, we demonstrate that the variational principle extends beyond quadratic dissipation through a reaction--diffusion system, 
where the proposed approach enables the recovery of the free energy and the switching rates through detailed balance. 
\end{abstract}

\section{Introduction}

Learning dynamics from observations is a central problem in scientific machine learning and data-driven modeling.
Depending on the application, learning may be based on individual
trajectories \cite{kessler1999estimating,bongini2017inferring,lu2022learning}
or population-level observations
\cite{schiebinger2019optimal,ma2021learning,bunne2022proximal}.
In this work, we focus on learning from microscopic observations of stochastic particle dynamics in the form of \emph{unpaired particle snapshots}: ensembles of particle samples observed at discrete times without knowledge of correspondences of individual particles across snapshots. Such data arise naturally in single-cell population dynamics with destructive measurements  \cite{schiebinger2019optimal} and in interacting-particle systems where individual identities may not be accessible \cite{wei2026unlabeled}. Learning macroscopic dynamics from such microscopic observations is also a fundamental problem in data-driven coarse-grained modeling \cite{huang2025statistical}.

A prototypical example is learning the unknown potential in the overdamped Langevin dynamics
\begin{equation}\label{eq:sde_1}
\dd X_t = -\nabla \psitrue(X_t) \dd t + \sqrt{2\varepsilon} \dd W_t,
\end{equation}
where $\psitrue:\R^d\to\R$ is an unknown potential, $W_t$ is a standard $d$-dimensional Brownian motion, and $\varepsilon>0$ is the diffusion coefficient. We assume that individual trajectories of
\eqref{eq:sde_1} are not observed. Instead, we have access only to unpaired particle snapshots at discrete times, $\{X_i^n\}_{i=1}^N\sim\rho(\cdot,t^n)$ for $n=0,1,\dots,K$, where $\rho(\x,t)$ is the probability density of $X_t$, $t^n=n\tau$ are the observation times, and no correspondence between $X_i^n$ and $X_j^{n+1}$ is available. Such data inform only the aggregate distribution at discrete times, so the natural object to learn is the macroscopic evolution of $\rho$, which satisfies the Fokker--Planck equation
\begin{equation}\label{eq:fp_1}
\partial_t \rho = \nabla\cdot(\rho \nabla \psitrue) +\varepsilon \Delta \rho,
\end{equation}
or,  equivalently, in continuity form,
\begin{equation}\label{eq:mean-velocity}
\partial_t \rho + \nabla\cdot(\rho \vtrue)=0,
\qquad
\vtrue = -\nabla \psitrue - \varepsilon \nabla \log \rho .
\end{equation}
Here, $\vtrue$ is the deterministic \emph{macroscopic} velocity. %

Equations~\eqref{eq:fp_1}--\eqref{eq:mean-velocity} suggest two
direct approaches to learning the unknown potential $\psitrue$.
At the \emph{PDE level}, one can construct a loss based on the
residual of the Fokker--Planck equation~\eqref{eq:fp_1}, in either
strong or weak form. The strong form requires estimating the
density derivatives $\partial_t\rho$ and $\Delta\rho$, which is
highly sensitive to sampling noise, whereas weak formulations use
integration by parts to avoid explicit estimation of density
derivatives at the cost of choosing suitable test
functions~\cite{messenger2022wsindy,gao2024selftest,blickhan2025dice}.
At the \emph{velocity level}, one can instead construct a loss
by matching the transport velocity $\vtrue$ in
\eqref{eq:mean-velocity}. This requires reconstructing both the
velocity field, typically through optimal-transport couplings
between consecutive snapshots~\cite{schiebinger2019optimal},
and the score $\nabla\log\rho$~\cite{vincent2011connection}.
Both approaches face difficulties for small $\varepsilon$,
as particles concentrate in low-potential regions over time.
The resulting reconstruction errors can compromise the recovery
of barriers and other features of the energy landscape.

The Fokker--Planck equation \eqref{eq:fp_1} possesses additional variational structure that can be exploited for learning. It is the Wasserstein gradient flow \cite{jordan1998variational,otto2001geometry,ambrosio2008gradient} of the free energy $\mathcal F[\rho] = \int_{\mathbb R^d} \bigl(\varepsilon\rho\log\rho+\psitrue\rho\bigr)\,\dd x$,
with the energy--dissipation (ED) law
\begin{equation}\label{eq:free-energy-basic}
  \frac{\dd}{\dd t} \mathcal{F} [\rho(t)]
  = -\int_{\mathbb{R}^d}\rho |{\bm v}|^2\dd x
  = -\int_{\mathbb{R}^d}\rho |\nabla \mu|^2\dd x,
\end{equation}
where  $\mu = \frac{\delta\mathcal{F}}{\delta\rho}$, and $\int_{\mathbb{R}^d}\rho |{\bm v}|^2\dd x$ and $\int_{\mathbb{R}^d}\rho |\nabla \mu|^2\dd x$ are two representations of the rate of energy dissipation. Conversely, the evolution equation for $\rho$ can be derived from this energy--dissipation structure using variational
principles, such as Onsager's principle \cite{doi2011onsager} or the energetic variational approach \cite{giga2017variational}. This is the modeling route of nonequilibrium thermodynamics, going back to Rayleigh and Onsager \cite{rayleigh1873some,onsager1931reciprocal,onsager1931reciprocalII}. Such variational structures can also be understood from the perspective of large-deviation principles for the underlying microscopic stochastic dynamics \cite{adams2011large,mielke2014relation}.

Since the energy--dissipation structure provides a physically interpretable description of the dynamics, it is natural to ask how variational structure can aid data-driven modeling \cite{yang2026data}. Existing approaches such
as OnsagerNet \cite{yu2021onsagernet} and Variational Onsager
Neural Networks (VONNs) \cite{huang2022variational} use the
variational structure by parameterizing unknown quantities such as the free energy, mobility, and dissipation potential. Approaches based on the
Jordan--Kinderlehrer--Otto (JKO) scheme
\cite{jordan1998variational,alvarez2021optimizing} instead match its
predictions to the observed snapshots \cite{bunne2022proximal} or
minimize its optimality gap \cite{andrade2025learning}. A further step is to use the energy--dissipation law itself to
construct the loss function. In our previous work
\cite{lu2024energetic,lu2026structure}, we explored this possibility
by penalizing violations of the energy--dissipation law for
learning generalized diffusion models. In particular, the
formulation in \cite{lu2026structure} adopts a symmetric form
of the dissipation, given by
$\frac12\int_{\mathbb R^d}\rho
(|{\bm v}|^2+|\nabla\mu|^2)\,\dd x$
for the Fokker--Planck equation, and minimizes the square of the
corresponding energy--dissipation residual.
Although this formulation has shown promising numerical results,
its loss is quartic in the parameters and may not be convex, even for
a linear parameterization of the unknown potential.

\begin{figure}[!t]
\centering
\begin{tikzpicture}[
    box/.style={rectangle, rounded corners=3pt, draw=black!70, thick, fill=gray!5, align=center, inner xsep=2.2pt, inner ysep=4pt, outer sep=0pt, font=\scriptsize},
    ours/.style={box, draw=figblue, very thick, fill=white},
    arr/.style={-{Stealth[length=2.2mm, width=1.6mm]}, thick, draw=black!75}
]
\node[ours, text width=119.5pt] (free) {
    \textbf{Free-energy learning}\\
    \textcolor{figblue!75!black}{(prescribed $\Psi$, this work)}\\[1pt]
    given $\z(t)$ and $\Psi$, unknown $\mathcal F_\theta$\\[2pt]
    $\min\limits_\theta\mathcal F_\theta(\z)\big|_{t_1}^{t_2}+\int\!\Psi^*(\z,-D\mathcal F_\theta)\,\dd t\vphantom{\min\limits_{\dot\z}}$};
\node[box, text width=112.5pt, left=5pt of free] (forward) {
    \textbf{Forward modeling}\\
    (Onsager's principle)\\[1pt]
    given $\mathcal F$ and $\Psi$, unknown $\dot\z\vphantom{(\mathcal F_\theta}$\\[2pt]
    $\min\limits_{\dot\z}\,\langle D\mathcal F(\z),\dot\z\rangle+\Psi(\z,\dot\z)\vphantom{\big|_{t_1}^{t_2}\int}$};
\node[box, text width=112.5pt, right=5pt of free] (diss) {
    \textbf{Dissipation learning}\\
    (prescribed $\mathcal F$)\\[1pt]
    given $\z(t)$ and $\mathcal F$, unknown $\Psi_\theta$\\[2pt]
    $\min\limits_\theta\int\!\Psi_\theta(\z,\dot\z)\!+\!\Psi_\theta^*(\z,-D\mathcal F)\,\dd t\vphantom{\min\limits_{\dot\z}\big|_{t_1}^{t_2}}$};
\node[box, font=\footnotesize, draw=black!85, very thick, fill=figblue!10, text width=0.9\textwidth, above=0.5cm of free] (fy) {
    \textbf{Fenchel--Young inequality}\\[1pt]
    $\dot{\mathcal F}(\z)+\Psi(\z,\dot\z)+\Psi^*(\z,-D\mathcal F(\z))\ge0$,\enspace
    with equality iff $\z$ is the gradient flow of $(\mathcal F,\Psi)$};
\draw[arr] (fy.south) -- ++(0,-0.2) -| (forward.north);
\draw[arr] (fy.south) -- ++(0,-0.2) -| (diss.north);
\draw[arr] (fy.south) -- (free.north);
\end{tikzpicture}%
\caption{Overview of the variational framework.}
\label{fig:conceptual_framework}
\end{figure}
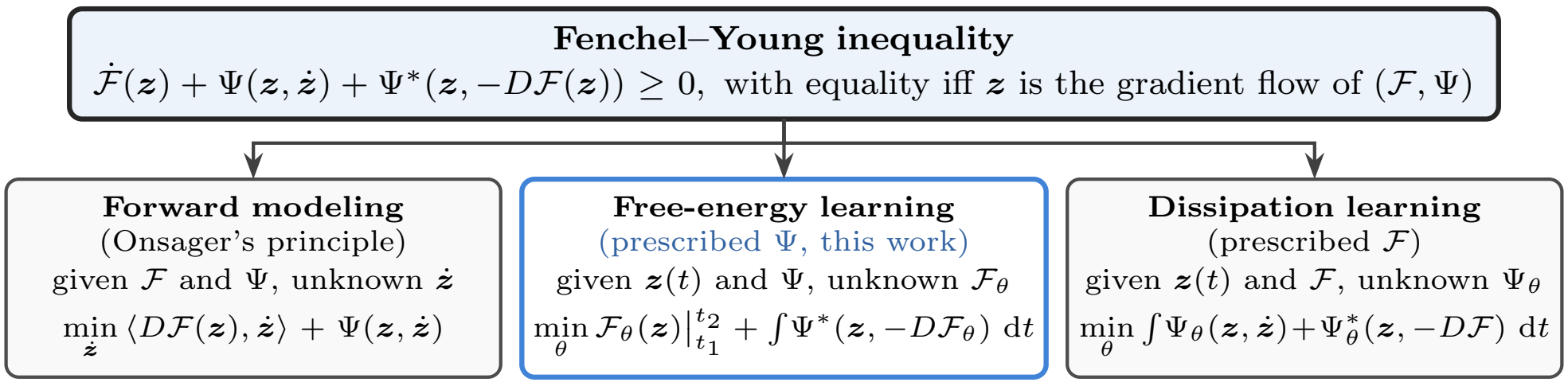

In this work, we revisit energy--dissipation-based learning
from a variational perspective. Rather than penalizing violations
of the energy--dissipation law, we develop a variational
principle for learning unknown free energies from observed
dynamics under a prescribed dissipation structure. 
The two expressions for the rate of energy dissipation in
\eqref{eq:free-energy-basic},
$\int_{\mathbb R^d}\rho|{\bm v}|^2\,\dd x$ and
$\int_{\mathbb R^d}\rho|\nabla\mu|^2\,\dd x$,
correspond to the primal and dual dissipation potentials,
expressed in terms of the transport velocity and the
thermodynamic driving force, respectively. More generally, for a state variable $\z$, let $\Psi(\z,\cdot)$
be a convex dissipation potential acting on the evolution rate
and $\Psi^*(\z,\cdot)$ its Legendre--Fenchel dual acting on
the thermodynamic driving force. By the Fenchel--Young
inequality, for any sufficiently regular curve $\z(t)$,
\begin{equation}\label{eq:FY-intro}
\frac{\dd}{\dd t}\mathcal F(\z(t))
+\Psi(\z,\dot\z)+\Psi^*(\z,-D\mathcal F(\z))\geq 0,
\end{equation}
with equality precisely when $\z(t)$ is the gradient flow
associated with $(\mathcal F,\Psi)$
\cite{ambrosio2008gradient,mielke2011gradient,peletier2014variational}.
The energy--dissipation law \eqref{eq:free-energy-basic}
is thus the equality case of this inequality. In forward modeling, Onsager's variational principle
determines the evolution rate by minimizing the Rayleighian
$\frac{\dd}{\dd t}\mathcal F+\Psi$ \cite{doi2011onsager},
whose minimum is $-\Psi^*(\z,-D\mathcal F(\z))$.
In inverse learning, the evolution $\z(t)$ is given, and
one may seek either the free energy or the dissipation
potential, with the other prescribed, as illustrated in
Figure~\ref{fig:conceptual_framework}.
In this paper, we focus on learning the free energy.
For learning the unknown potential in the Fokker--Planck equation \eqref{eq:fp_1},
the inequality \eqref{eq:FY-intro} leads to
\begin{equation}\label{eq:learning-principle-intro}
\min_\theta\left\{
\mathcal F_\theta[\rho(t_2)]-\mathcal F_\theta[\rho(t_1)]
+\frac12\int_{t_1}^{t_2}\int_{\mathbb R^d}
\rho|\nabla\mu_\theta|^2\,\dd x\,\dd t
\right\},
\end{equation}
where $\mathcal F_\theta$ is the free energy with $\psitrue$ replaced by
the parameterized potential $\psi_\theta$, and
$\mu_\theta=\delta\mathcal F_\theta/\delta\rho$. This is an unsquared version of the ED loss in our previous work
\cite{lu2026structure}, up to a parameter-independent term, and yields a convex quadratic optimization problem under a linear parameterization.
Furthermore, the loss \eqref{eq:learning-principle-intro} no longer
requires velocity reconstruction. It can be further
reformulated in terms of particle averages, without estimating the density or its score,
making it particularly suitable for learning from unpaired
particle snapshots. The loss \eqref{eq:learning-principle-intro}
and its score-free form are equivalent to the self-test losses
\cite{gao2024selftest,wei2026unlabeled}, and similar quadratic losses
have been derived for interaction potentials
\cite{lang2022learning,carrillo2025nonlocal}.

The variational principle here provides a framework in which both the construction of
physical models and the learning of their unknown ingredients
are based on the same energy--dissipation structure.
The learned model is therefore thermodynamically consistent by
construction. Among the models that can
reproduce the observations, this structure selects the physically
meaningful ones, which can enhance the identifiability of unknown
constitutive quantities. For example, unpaired snapshots reveal only
the evolution of the density, which different drift fields
may share \cite{ma2021learning}; the structure
selects the one generated by a free energy. Similarly, in systems
involving multiple physical mechanisms coupled through a
common free energy, it enforces
detailed balance in the inferred model, as illustrated in Section~\ref{sec:numerics-two-state}.

The remainder of the paper is organized as follows. Section~\ref{sec:framework} reviews the variational structure
of gradient flows and existing learning approaches.
Section~\ref{sec:fp} develops the variational learning
principle and analyzes its finite-sample properties.
Section~\ref{sec:numerics} presents numerical experiments
on external potentials and McKean--Vlasov interactions.
Section~\ref{sec:numerics-two-state} treats
a two-state diffusion--jump system, illustrating the extension of the variational
principle beyond quadratic dissipation.
Section~\ref{sec:discussion} concludes the paper.

\section{Preliminaries}
\label{sec:framework}

\subsection{Variational structure of gradient flows}
\label{sec:SDE-to-FP}

We first recall the variational structure of gradient flows and its characterization through the Fenchel--Young inequality. Let $\mathcal M$ be a state manifold, possibly infinite-dimensional. At each state $\z \in \mathcal M$, let $s \in T_{\z}\mathcal M$ denote a rate of evolution and $\xi\in T_{\z}^*\mathcal M$ a generalized force. %
A typical gradient-flow equation can be written in two equivalent forms \cite{mielke2011gradient, peletier2014variational}:
\begin{equation}\label{eq:gradient-flow}
 \dot{\z} = -\mathcal K(\z)D\mathcal F(\z),
 \qquad\text{or}\qquad
 \mathcal G(\z)\dot{\z} = -D\mathcal F(\z).
\end{equation}
Here, $\mathcal{F}: \mathcal{M} \rightarrow \mathbb{R}$ is a (differentiable) free energy functional, $D\mathcal F(\z)\in T_{\z}^*\mathcal M$ is its Fr\'echet derivative, $\mathcal K(\z):T_{\z}^*\mathcal M\to T_{\z}\mathcal M$ is the Onsager operator, and $\mathcal G(\z):T_{\z}\mathcal M\to T_{\z}^*\mathcal M$ is the corresponding metric operator; both are symmetric and positive definite \cite{mielke2011gradient}. We write $\langle\cdot,\cdot\rangle$ for the duality pairing between $T_{\z}^*\mathcal M$ and $T_{\z}\mathcal M$. For simplicity, we assume that $\mathcal K$ is invertible and sufficiently regular, so that $\mathcal G=\mathcal K^{-1}$ induces a Riemannian metric defined by $g_{\z}(s_1,s_2)=\langle\mathcal G(\z)s_1,s_2\rangle$, and the two formulations in \eqref{eq:gradient-flow} are equivalent. 
Along a smooth solution, the chain rule gives the energy--dissipation law of the gradient flow \eqref{eq:gradient-flow}:
\begin{equation}\label{eq:energy-dissipation-abstract}
 \frac{\dd}{\dd t}\mathcal F(\z(t))
 = -\langle D\mathcal F(\z),\mathcal K(\z)D\mathcal F(\z)\rangle
 = -\langle\mathcal G(\z)\dot\z,\dot\z\rangle.
\end{equation}
Hence, the choice of $\mathcal G(\z)$ or $\mathcal K(\z)$ characterizes the dissipation. 

The two representations of
the rate of energy dissipation in
\eqref{eq:energy-dissipation-abstract} are encoded by the dissipation potential and its dual:
\begin{equation}\label{quad-dissipation}
\Psi(\z,s)=\frac12\langle\mathcal G(\z)s,s\rangle,
\qquad
\Psi^*(\z,\xi)=\frac12\langle\xi,\mathcal K(\z)\xi\rangle.
\end{equation}
The two dissipation potentials in \eqref{quad-dissipation} are convex conjugates. In particular,
\begin{equation}\label{eq:LF-dual}
\Psi^*(\z,\xi)
=\sup_{s\in T_{\z}\mathcal M}
\bigl\{\langle\xi,s\rangle-\Psi(\z,s)\bigr\}.
\end{equation}
The Legendre--Fenchel duality implies the Fenchel--Young inequality
\begin{equation}\label{eq:FY}
\Psi(\z,s)+\Psi^*(\z,\xi)\geq\langle\xi,s\rangle,
\end{equation}
with equality if and only if $\xi\in\partial_s\Psi(\z,s)$, which is equivalent to $s\in\partial_\xi\Psi^*(\z,\xi)$.
For the quadratic potentials \eqref{quad-dissipation}, this relation reduces to \(\mathcal G(\z)s=\xi\), or equivalently \(s=\mathcal K(\z)\xi\). Taking $s=\dot{\z}$ and $\xi=-D\mathcal F(\z)$ in \eqref{eq:FY} and using the chain rule, we obtain
$\frac{\dd}{\dd t}\mathcal F(\z(t))+\Psi(\z,\dot\z)+\Psi^*(\z,-D\mathcal F(\z))\ge0$
along any sufficiently regular trajectory, with equality if and only if $\z(t)$ solves \eqref{eq:gradient-flow}, in which case it reduces to \eqref{eq:energy-dissipation-abstract}.

The above characterization of gradient flows through
the equality case of the Fenchel--Young inequality extends
beyond quadratic dissipation. More generally, let
$\Psi(\z,\cdot):T_{\z}\mathcal M\to[0,\infty]$
be convex and lower semicontinuous, with $\Psi(\z,0)=0$,
and define its dual $\Psi^*$ by \eqref{eq:LF-dual}.
This formulation accommodates both degenerate quadratic
and nonquadratic dissipation potentials, for which the
relation between rates and forces may be nonlinear or
multivalued \cite{mielke2014relation,peletier2014variational}.
Since the above inequality holds for any such $\Psi$, it suffices to impose the opposite inequality, in integrated form.
\begin{definition}[Generalized gradient flow {\cite[Definition~1]{peletier2014variational}}]\label{def:ggf}
 An absolutely continuous curve $\z:[0,T]\to\mathcal M$ is a generalized gradient flow of $(\mathcal M,\mathcal F,\Psi)$ if it satisfies the energy--dissipation inequality
 \begin{equation}\label{eq:gradient-flow-inequality}
 \mathcal F(\z(t))-\mathcal F(\z(0))
 +\int_0^t\bigl[\Psi(\z(r),\dot\z(r))+\Psi^*(\z(r),-D\mathcal F(\z(r)))\bigr]\,\dd r
 \le0,\quad t\in[0,T].
 \end{equation}
\end{definition}
Under the chain rule, the Fenchel--Young
inequality \eqref{eq:FY} implies that the left-hand side
of \eqref{eq:gradient-flow-inequality} is
nonnegative along every curve. Together, \eqref{eq:FY} and
\eqref{eq:gradient-flow-inequality} therefore force equality,
so Definition~\ref{def:ggf} is equivalent to the
generalized gradient-flow relation
$-D\mathcal F(\z)\in\partial_s\Psi(\z,\dot{\z})$, or equivalently $\dot{\z}\in\partial_{\xi}\Psi^*(\z,-D\mathcal F(\z))$,
almost everywhere.

Definition~\ref{def:ggf} generalizes De Giorgi's notion of
curves of maximal slope \cite{ambrosio2008gradient,de1980problemi},
originally formulated in metric spaces, where $\Psi$ and $\Psi^*$
are half the squares of the metric speed and of the slope of
$\mathcal F$, respectively. A gradient flow can be understood as a
steepest-descent evolution of the free energy $\mathcal{F}$, with the notion of
steepest descent determined by the dissipation potential $\Psi$. Indeed,
by \eqref{eq:FY}, the decrease
$\mathcal F(\z(0))-\mathcal F(\z(t))$ along any curve is at most
$\int_0^t[\Psi(\z,\dot\z)+\Psi^*(\z,-D\mathcal F(\z))]\,\dd r$, and
\eqref{eq:gradient-flow-inequality} requires this upper bound to be
attained. Equivalently, gradient flows are the curves
for which the left-hand side of \eqref{eq:gradient-flow-inequality}
at $t=T$ attains its minimum value zero.
Another related variational formulation is the
Brezis--Ekeland--Nayroles principle
\cite{brezis1976principe,brezis1976principeII,
nayroles1976deux,stefanelli2008brezis},
which instead applies Fenchel duality to the
convex free energy and characterizes the evolution
through a different trajectory minimization problem.

\subsubsection{Forward modeling} 
For forward modeling, Onsager's variational principle determines the evolution rate
by minimizing the \emph{Rayleighian}
\begin{equation}\label{eq:Rayleighian}
 \mathcal R(\z,s):= \Psi(\z,s) + \langle D\mathcal F(\z),s\rangle
\end{equation}
over rates \cite{doi2011onsager}. By the Fenchel--Young inequality, for any fixed state
$\z$, the Rayleighian is bounded below by
$-\Psi^*(\z,-D\mathcal F(\z))$, which is independent
of the rate $s$. Onsager's variational principle
selects the rate that attains this lower bound,
yielding the force balance
$-D\mathcal F(\z)\in\partial_s\Psi(\z,\dot{\z})$. The energetic variational approach (EnVarA)
\cite{giga2017variational,liu2009introduction,hyon2010energetic,wang2020field}
provides a mechanical interpretation of this force balance
in overdamped continuum mechanical systems. In the Lagrangian description,
the state variable $\z$ represents the flow map.
The least action principle yields the conservative force $-D\mathcal F(\z)$,
while the maximum dissipation principle gives the
dissipative force $\partial_{\dot{\z}}\Psi(\z,\dot{\z})$. These are physical forces acting on the continuum, and their balance, in the absence
of inertia, gives the same relation.

\subsubsection{Variational structure of the Fokker--Planck equation} The Fokker--Planck equation \eqref{eq:fp_1} admits two related gradient-flow formulations: one in the flat $L^2(\rho_0)$ geometry of flow maps \cite{evans2005diffeomorphisms, junge2017fully,liu2020lagrangian}, and the other in the Wasserstein geometry of densities \cite{jordan1998variational, otto2001geometry}. Let $\rho_0$ be a smooth positive initial density, and let $\x(\X,t)$ be a smooth flow map transporting $\rho_0$. We assume that $\x(\cdot,t)$ is an orientation-preserving diffeomorphism, with $\rho(\x(\X,t),t) =\rho_0(\X) / \det\nabla_{\X}\x(\X,t)$, so that $\rho(\cdot,t)=\x(\cdot,t)_\#\rho_0$. All quantities below are assumed sufficiently regular and integrable. With the flow map as the state variable, the free energy \eqref{eq:free-energy-basic} can be written as
\begin{equation}\label{eq:Lagrangian-FP}
    \mathcal F[\x]
    =\int_{\R^d}\rho_0(\X)
    \Bigl(
        \varepsilon\ln\frac{\rho_0(\X)}{\det\nabla_{\X}\x(\X)}
        +\psi(\x(\X))
    \Bigr)\dd\X .
\end{equation}
Under the weighted $L^2(\rho_0)$ identification of tangent and cotangent spaces, rates $s$ and forces $\xi$ are represented by vector fields on the reference configuration, with duality pairing $\langle\xi,s\rangle=\int_{\R^d}\,\xi\cdot s \, \rho_0 \dd\X$. The dissipation potentials are the quadratic ones of \eqref{quad-dissipation} with $\mathcal G=\mathcal K=\mathrm{Id}$, $\Psi(\x,s)=\frac12\int_{\R^d}\rho_0|s|^2\,\dd\X$ and $\Psi^*(\x,\xi)=\frac12\int_{\R^d}\rho_0|\xi|^2\,\dd\X$.
A variation of \eqref{eq:Lagrangian-FP} gives $D\mathcal F[\x][s]=\int_{\R^d}\rho_0\,(\nabla\mu\circ\x)\cdot s\,\dd\X$, where $\mu=\delta\mathcal F/\delta\rho=\varepsilon(\ln\rho+1)+\psi$ is evaluated at $\rho=\x_\#\rho_0$. Thus, the weighted $L^2(\rho_0)$ representative of $D\mathcal F[\x]$ is $(\nabla\mu)\circ\x$. The gradient flow \eqref{eq:gradient-flow} is therefore $\dot\x=-(\nabla\mu)\circ\x$; its Eulerian velocity $\v=\dot\x\circ\x^{-1}=-\nabla\mu$ transports $\rho$ by the continuity equation $\partial_t\rho+\nabla\cdot(\rho\v)=0$, which is the Fokker--Planck equation \eqref{eq:fp_1}. In this geometry, the Fenchel--Young inequality \eqref{eq:FY} can be expressed entirely in Eulerian quantities. For a smooth curve of flow maps with Eulerian velocity $\v$, the chain rule gives $\frac{\dd}{\dd t}\mathcal F[\x(t)]=\int_{\R^d}\rho_0\,(\nabla\mu\circ\x)\cdot\dot\x\,\dd\X=\int_{\R^d}\rho\,\v\cdot\nabla\mu\,\dd\x$. Consequently,
\begin{equation}\label{eq:FY-FP}
    \frac{\dd}{\dd t}\mathcal F[\rho(t)]
    +\frac12\int_{\R^d}\rho|\v|^2\,\dd\x
    +\frac12\int_{\R^d}\rho|\nabla\mu|^2\,\dd\x
    =\frac12\int_{\R^d}\rho|\v+\nabla\mu|^2\,\dd\x\;\geq\;0
\end{equation}
for every sufficiently regular density--velocity pair satisfying $\partial_t\rho+\nabla\cdot(\rho\v)=0$. %

\begin{remark}[Wasserstein gradient-flow formulation]\label{rem:wasserstein}
The Fokker--Planck equation \eqref{eq:fp_1} is also the gradient flow of $\mathcal F$ in the Wasserstein space $(\mathcal P_2(\R^d),W_2)$ \cite{jordan1998variational,otto2001geometry,ambrosio2008gradient}. Formally, in Otto's calculus \cite{otto2001geometry}, tangent vectors are density rates $s$ of zero integral, and cotangent vectors are potentials $\xi$ modulo additive constants, with the pairing $\langle\xi,s\rangle=\int_{\R^d}\xi s\,\dd\x$. The Onsager operator $\mathcal K_\rho\xi=-\nabla\cdot(\rho\nabla\xi)$ gives the dual dissipation potential
\begin{equation}\label{eq:Psi-FP}
    \Psi_\rho^*(\xi)
    =\frac12\langle\xi,\mathcal K_\rho\xi\rangle
    =\frac12\int_{\R^d}\rho|\nabla\xi|^2\,\dd\x .
\end{equation}
Its Legendre--Fenchel dual is $\Psi_\rho(s)=\frac12\inf\{\int_{\R^d}\rho|\v|^2\,\dd\x:\ s+\nabla\cdot(\rho\v)=0\}$; whenever finite, the infimum is attained by a unique velocity, which lies in the $L^2(\rho)$ closure of gradient fields. In the metric formulation \cite{ambrosio2008gradient}, under suitable regularity assumptions, the squared metric derivative and slope are $|\rho'|_{W_2}^2=2\Psi_\rho(\partial_t\rho)$ and $|\partial\mathcal F|_{W_2}^2=2\Psi_\rho^*(-\mu)$, so the energy--dissipation inequality defining curves of maximal slope is \eqref{eq:gradient-flow-inequality} for the pair $(\Psi_\rho,\Psi_\rho^*)$. The Lagrangian dissipation in \eqref{eq:FY-FP} may also include velocity components ${\bm w}$ satisfying $\nabla\cdot(\rho{\bm w})=0$, and is therefore bounded below by $\Psi_\rho(\partial_t\rho)$. Along the Fokker--Planck flow, $\v=-\nabla\mu$ is a gradient field and attains this lower bound. The two formulations share the same energy increment and dual dissipation, and hence yield the same loss function \eqref{eq:learning-principle-intro}.
\end{remark}

\subsection{PDE-, velocity-, and ED-based learning from snapshots}
\label{sec:existing}
In this subsection, we review PDE-based \cite{messenger2022wsindy,gao2024selftest,blickhan2025dice}, velocity-based \cite{schiebinger2019optimal,neklyudov2023action,terpin2024learning}, and ED-based \cite{lu2024energetic,lu2026structure} losses for learning the potential in the Fokker--Planck equation from snapshot data. Throughout, $\rho$ and $\v$ denote the true density and mean velocity, which satisfy $\partial_t\rho+\nabla\cdot(\rho\v)=0$, while $\hat\v$ and $\widehat{\nabla\log\rho}$ denote the velocity and score reconstructed from the snapshots. We write $\hat\rho^n$ for the empirical measure of the particles of snapshot $n$ at time $t^n$, $n=0,\dots,N_t$, and $\hat\rho^n_h$ for its kernel density estimate with bandwidth $h$. Here $N_t=K$ is the number of snapshot intervals and $\Delta t=\tau$ their spacing, uniform in all experiments.

All the expectations $\E_{\hat\rho^n}[f]$ below are thus averages over the particles of snapshot $n$. In the velocity- and ED-based losses, the kernel estimate enters only through its logarithm and its score $\widehat{\nabla\log\rho^n}=\nabla\log\hat\rho^n_h$ evaluated at the particles, and the free energy of a snapshot is evaluated as $\mathcal F_\theta[\hat\rho^n]=\E_{\hat\rho^n}[\psi_\theta+\varepsilon\log\hat\rho^n_h]$. All losses below are empirical losses on the snapshots, and we drop additive terms that do not depend on $\theta$. %

\subsubsection{PDE-based formulation}
\label{sec:PDE-level}

The first type of loss is obtained from the residual of the Fokker--Planck equation, with a strong form given by
\begin{equation}\label{eq:pde_strong}
 \mathcal L_{\rm PDE}(\theta)
 =\frac1{N_t}\sum_{n=0}^{N_t-1}\mathbb E_{\hat\rho^n}\bigl|\partial_t \hat\rho^n_h - \nabla\cdot(\hat\rho^n_h \nabla\psi_\theta)-\varepsilon\Delta \hat\rho^n_h \bigr|^2.
\end{equation}
It requires the derivatives $\partial_t\hat\rho_h$ and $\Delta\hat\rho_h$ of the kernel density estimate.
Testing \eqref{eq:fp_1} against smooth functions $\varphi(\x,t)$, integrating by parts in time and space under suitable boundary conditions or decay at infinity, approximating the time integral by the left-endpoint rule, and replacing the density by the empirical measures, we obtain, for a family of test functions $\mathcal T$, the space--time weak loss
\begin{equation}\label{eq:pde_weak}
\mathcal L^{\mathrm{weak}}_{\rm PDE}(\theta) = \frac{1}{N_t}\sum_{n=0}^{N_{t} - 1}\sum_{\varphi\in\mathcal T}
\Bigl| \mathbb E_{\hat\rho^{n+1}}[\varphi^{n+1}]
-\mathbb E_{\hat\rho^n}[\varphi^n] - \Delta t\, \mathbb E_{\hat\rho^n}\bigl[
\partial_t\varphi^n
-\nabla\psi_\theta\cdot\nabla\varphi^n
+\varepsilon\Delta\varphi^n
\bigr] \Bigr|^2,
\end{equation}
where $\varphi^n=\varphi(\cdot,t^n)$ and $\partial_t\varphi^n=(\partial_t\varphi)(\cdot,t^n)$. This loss requires no density estimate, but the test family $\mathcal T$ must be sufficiently rich to identify the unknown potential while remaining well-conditioned \cite{messenger2022wsindy,lang2022learning}.

\subsubsection{Velocity-based formulation}
\label{sec:velocity-level}

The second type of loss matches the velocity field directly using \eqref{eq:mean-velocity},
\begin{equation}\label{eq:vel_discrete}
 \mathcal L_{\rm vel}(\theta)
 =\frac1{N_t}\sum_{n=0}^{N_t-1}
 \mathbb E_{\hat\rho^n}\bigl[\bigl|\hat\v^n+\nabla\psi_\theta+\varepsilon\widehat{\nabla\log\rho^n}\bigr|^2\bigr],
\end{equation}
where $\hat\v^n$ is the velocity reconstructed at the particles $\x_i^n$ of snapshot $n$.
A loss of this form, with the velocity given by the displacement along OT couplings of consecutive snapshots, is used in \texttt{JKOnet$^*$} \cite{terpin2024learning}. Related velocity-based approaches include OT-based trajectory inference \cite{schiebinger2019optimal}, flow matching \cite{lipman2022flow}, and action matching \cite{neklyudov2023action}. Velocity matching avoids $\Delta\hat\rho_h$ but requires both velocity and score reconstruction.

Scores can be estimated by KDE, denoising score matching \cite{vincent2011connection}, or normalizing flows. All incur estimation bias, especially in high-potential regions, which are exponentially undersampled near equilibrium since $\rho\propto e^{-\psitrue/\varepsilon}$. The mean velocity cannot be estimated directly, because trajectory correspondences are unavailable. A widely used approach couples consecutive snapshots by optimal transport (OT) \cite{schiebinger2019optimal}. We use entropic regularization with squared Euclidean cost, uniform marginals, and regularization parameter $\varepsilon_{\rm OT}$, and set $\hat\v^n(\x_i^n)=(T^n(\x_i^n)-\x_i^n)/\Delta t$, where $T^n(\x_i^n)=\sum_j\pi^n_{ij}\x_j^{n+1}\big/\sum_j\pi^n_{ij}$ is the barycentric projection of the coupling $\pi^n$. This reconstruction is biased by the entropic smoothing of the coupling, the averaging over multiple targets, and the diffusive motion within each time step. Due to velocity reconstruction, the displacement error is amplified by the factor $1/\Delta t$.

\subsubsection{ED-based formulation}
\label{sec:motivation}

The third type of loss penalizes violations of the energy--dissipation law. In \cite{lu2024energetic}, we considered the law in its dual form $\frac{\dd}{\dd t}\mathcal F=-2\Psi^*$ (Section~\ref{sec:SDE-to-FP}),
which leads to the squared residual loss
\begin{equation}\label{eq:naive-ed-loss}
\begin{aligned}
\mathcal L_{\mathrm{ED}}^{\mathrm{asym}}(\theta)
=\frac{1}{N_t}\sum_{n=0}^{N_t-1}
\bigg|
&\mathcal F_\theta[\hat\rho^{n+1}]
-\mathcal F_\theta[\hat\rho^n] +\Delta t\,\mathbb E_{\hat\rho^n}
\left[
\left|
\nabla\psi_\theta
+\varepsilon\widehat{\nabla\log\rho^n}
\right|^2
\right]
\bigg|^2.
\end{aligned}
\end{equation}
This asymmetric loss, which involves only the dual dissipation, does not need velocity reconstruction: all integrals are approximated by particle averages, using only estimates of the score and the log-density.
However, a vanishing ED residual does not imply that the learned potential generates the observed dynamics. In fact, the continuum residual is $\frac{\dd}{\dd t}\mathcal F_\theta+2\Psi^*(-D\mathcal F_\theta)=\int\rho\,\nabla\mu_\theta\cdot(\v+\nabla\mu_\theta)\,\dd\x$,
which can vanish with $\v\neq-\nabla\mu_\theta$ because the integrand is not sign-definite.
The inverse problem may therefore be underdetermined.

This limitation motivates the symmetric formulation introduced in
\cite{lu2026structure}, which penalizes the energy--dissipation law in the form $\frac{\dd}{\dd t}\mathcal F= - \Psi^* - \Psi$. 
Therein, we observed better performance with the symmetric, squared loss
\begin{equation}\label{eq:ED-loss-squared}
\mathcal L_{\mathrm{ED}}^{\mathrm{sq}}(\theta)
=\frac{1}{N_t}\sum_{n=0}^{N_t-1}
\Bigl|
\mathcal F_\theta[\hat\rho^{n+1}]
-\mathcal F_\theta[\hat\rho^n]
+\frac{\Delta t}{2}\E_{\hat\rho^n}
\bigl[|\nabla\psi_\theta+\varepsilon\widehat{\nabla\log\rho^n}|^2
+|\hat\v^n|^2\bigr]
\Bigr|^2,
\end{equation}
where $\hat\v^n$ is the velocity reconstructed by OT at time $t^n$ (Section~\ref{sec:velocity-level}).
Although this formulation requires velocity reconstruction,
it has been shown to be more robust than the asymmetric
one \cite{lu2026structure}. This can be understood from its continuum form:
by \eqref{eq:FY-FP} applied to $\mathcal F_\theta$, the symmetric ED residual equals
$\frac12\int\rho|\v+\nabla\mu_\theta|^2\,\dd\x$,
which is nonnegative and vanishes if and only if
$\v=-\nabla\mu_\theta$ $\rho$-almost everywhere.

\begin{remark}
When the training data mainly consist of snapshots collected near equilibrium, the asymmetric and symmetric ED losses may yield similar results. Indeed, at equilibrium, $\v=0$ and $\partial_t\rho=0$,
so both losses essentially minimize the same quantity $ | \mathbb{E}_{\rho^{\infty}}|\nabla\mu_\theta (\rho^{\infty})|^2 |^2 $ and have the same minimizers. A similar behavior can be expected near equilibrium, provided that the changes in the free energy and the reconstructed velocities are sufficiently small.
\end{remark}

\subsubsection{Comparison of the losses}
At the continuum level, the time average of the symmetric ED residual $\frac12\int\rho|\v+\nabla\mu_\theta|^2\,\dd\x$ is one half of the population counterpart of the velocity-matching loss \eqref{eq:vel_discrete}. Squaring the residual of each interval, as in \eqref{eq:ED-loss-squared}, changes the loss function: in the continuum, both losses vanish at the same candidates when the true potential is representable, but their minimizers can differ for a misspecified class. On finite snapshots, the two losses can behave very differently, as the following example shows.

We consider a one-dimensional double-well potential
$\psitrue(x)=\tfrac14x^4-\tfrac12x^2$.
We simulate \eqref{eq:sde_1} with $\varepsilon=0.1$, using $1000$ particles initially drawn from
$\mathcal N(0,1.5^2)$ and $50$ Euler--Maruyama steps with step size $0.01$; the data consist of snapshots up to $T=0.5$.
The density and score are estimated using a Gaussian KDE with bandwidth $h=0.1$, while the velocity is reconstructed by entropic OT with $\varepsilon_{\rm OT}=0.05$ and $2000$ Sinkhorn iterations. All methods use the same particle snapshots, and the reconstructed quantities are shared whenever required.

\begin{figure}[!htbp]
\centering
\begin{minipage}[c]{0.45\linewidth}\centering
\includegraphics[width=\linewidth]{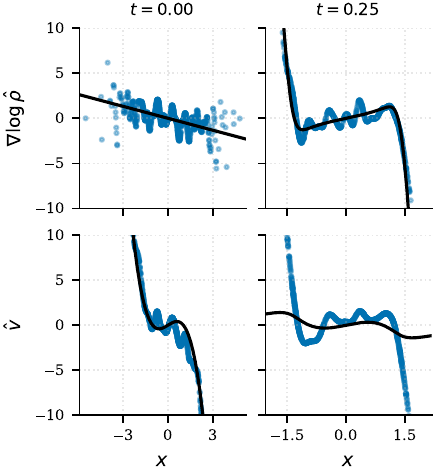}
\end{minipage}\hspace{1em}
\begin{minipage}[c]{0.46\linewidth}\centering
\includegraphics[width=\linewidth]{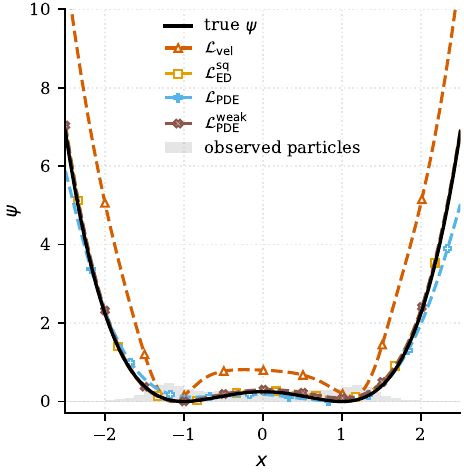}
\end{minipage}%
\caption{Left: KDE score (top) and OT velocity (bottom) at the particles (blue) at $t=0$ and $t=0.25$, compared with those of a finite-volume solution of \eqref{eq:fp_1} (black; Scharfetter--Gummel fluxes on $3200$ cells of $[-8,8]$ with no-flux boundaries, implicit Euler with step $5\times10^{-5}$). Right: potentials learned with the velocity-matching loss, the squared ED loss, and the strong and weak PDE forms, with the histogram of all observed positions.}
\label{fig:motivating_example}
\end{figure}

We compare the strong- and weak-form PDE losses \eqref{eq:pde_strong} and \eqref{eq:pde_weak},
the velocity-matching loss \eqref{eq:vel_discrete}, and the squared ED loss \eqref{eq:ED-loss-squared}.
The strong-form loss uses the KDE spatial derivatives and the forward time difference $(\hat\rho^{n+1}_h-\hat\rho^n_h)/\tau$ at the particles of snapshot $n$, while the weak-form loss uses $16$ compactly supported test functions $\varphi_c(x)=(1-(x-c)^2/a^2)_+^4$
in the family of \cite{messenger2022wsindy},
with equispaced centers and radius $a$ equal to twice
the center spacing.
All potentials are represented by the same single-hidden-layer $\tanh$ network of width $32$ and trained for $1500$ full-batch Adam steps with learning rate $5\times10^{-3}$ and the same initialization. %

Figure~\ref{fig:motivating_example} shows the reconstructed fields and learned potentials. The KDE score oscillates around the score of the Fokker--Planck solution, and, as the particles concentrate in the wells, the reconstructed OT velocity deviates significantly from the velocity $-\nabla\psitrue-\varepsilon\nabla\log\rho$ of that solution, most strongly at the edges of the particle cloud. Velocity matching severely overestimates the barrier and the outer walls.
In contrast, \eqref{eq:ED-loss-squared} recovers both wells, the barrier, and the outer walls, as does the weak-form PDE loss, while the strong-form loss underestimates the walls. 

The motivating example shows that the energy--dissipation
formulation can substantially improve potential recovery,
even when the same reconstructed velocity and score are used.
One important difference is that velocity matching relies
on pointwise velocity information, whereas the squared
ED loss uses the velocity only through its averaged
dissipation $\frac12\mathbb E_{\hat\rho^n}[|\hat\v^n|^2]$.
This raises a natural question: can we learn the free
energy from its dissipation structure without reconstructing
the velocity field?
In the next section, we revisit energy--dissipation-based
learning from the perspective of the Fenchel--Young
inequality, which provides a variational justification
for an unsquared ED loss and allows us to eliminate
velocity reconstruction at the population level.

\section{Variational Learning of Free Energies}
\label{sec:fp}\label{sec:bias}

In this section, we derive a variational principle for learning unknown free energies from the Fenchel--Young inequality, apply it to the linear Fokker--Planck equation, and analyze the identifiability, conditioning, and finite-sample stability of the resulting loss functions.

\subsection{Fenchel--Young inequality as a learning principle}
\label{sec:ED-principle}

As discussed in Section~\ref{sec:SDE-to-FP}, a gradient flow is characterized by the Fenchel--Young inequality \eqref{eq:FY} with $s=\dot\z$ and $\xi=-D\mathcal F(\z)$: the energy--dissipation gap on the left-hand side of \eqref{eq:gradient-flow-inequality} is nonnegative along any sufficiently regular curve and vanishes if and only if $\z(t)$ is a gradient flow of $\mathcal F$ with respect to $\Psi$. This characterization provides a common basis for forward modeling and inverse learning. In forward modeling, $\mathcal F$ and $\Psi$ are given, and Onsager's variational principle determines the evolution rate by minimizing the Rayleighian \eqref{eq:Rayleighian}. 

In inverse learning, the trajectory $\z(t)$ is given, and the goal is
to identify the underlying energy--dissipation structure, which is not uniquely determined by the evolution equation alone \cite{liu2020lagrangian,duan2019numerical}. For example, for $m>1$, the porous-medium equation
$\partial_t\rho=\Delta\rho^m$ is the Wasserstein gradient flow of
$\mathcal F_W[\rho]=\frac{1}{m-1}\int\rho^m\,\dd\x$, with mobility
$\rho$, and also the $H^{-1}$ gradient flow of
$\mathcal F_{H^{-1}}[\rho]=\frac{1}{m+1}\int\rho^{m+1}\,\dd\x$,
with constant mobility.
We therefore consider two inverse problems, in which either the free energy or the dissipation
potential is sought while the other is prescribed. When $\Psi$ is prescribed, we parameterize the unknown free energy
as $\mathcal F_\theta$ and minimize the dual Rayleighian
$\langle D\mathcal F_\theta(\z),\dot\z\rangle+\Psi^*(\z,-D\mathcal F_\theta(\z))$,
which by the Fenchel--Young inequality is bounded below by
$-\Psi(\z,\dot\z)$. Similarly, when $\mathcal F$ is prescribed, we
parameterize the unknown dissipation potential as $\Psi_\theta$ and minimize
$\Psi_\theta(\z,\dot\z)+\Psi_\theta^*(\z,-D\mathcal F(\z))$, which is
bounded below by $-\frac{\dd}{\dd t}\mathcal F(\z)$. In both cases
(Figure~\ref{fig:conceptual_framework}), the lower bound is independent
of $\theta$, and equality holds precisely when the corresponding
energy--dissipation structure generates the observed dynamics.

In this work, we focus on learning the free energy under a prescribed
dissipation structure. Integrating the dual Rayleighian over
$[t_1,t_2]$ and applying the chain rule gives the natural loss function
\begin{equation}\label{eq:dual-Rayleighian-learning}
\begin{aligned}
J_{\mathrm{ED}}(\theta)
&=\mathcal F_\theta(\z(t_2))-\mathcal F_\theta(\z(t_1))
+\int_{t_1}^{t_2}
\Psi^*\bigl(\z(t),-D\mathcal F_\theta(\z(t))\bigr)\,\dd t. %
\end{aligned}
\end{equation}
Importantly, the loss function $J_{\mathrm{ED}}(\theta)$ no longer
involves the evolution rate $\dot\z$, and its lower bound
$-\int_{t_1}^{t_2}\Psi(\z,\dot\z)\,\dd t$ is attained
precisely when $\z$ is a gradient flow of $\mathcal F_\theta$ with
respect to $\Psi$ on $[t_1,t_2]$, provided that such a free energy
exists within the prescribed hypothesis class.

When the observed curve is itself a gradient flow of some free energy $\mathcal F_*$, the gap between the loss and its lower bound can be written explicitly as a Bregman divergence of the dual dissipation potential.

\begin{proposition}[Bregman form of the excess loss]\label{prop:bregman-gap}
Let $\z$ be a gradient flow of $(\mathcal F_*,\Psi)$ on $[t_1,t_2]$, so that $\dot\z=\partial_\xi\Psi^*(\z,\xi_*)$ with $\xi_*=-D\mathcal F_*(\z)$. Assume that $\Psi^*(\z,\cdot)$ is convex and differentiable, that the chain rule holds along $\z$ for $\mathcal F_*$ and for every $\mathcal F_\theta$ in the hypothesis class, and that all terms below are integrable. Write $\xi_\theta=-D\mathcal F_\theta(\z)$, let $J_{\mathrm{ED}}(*)$ be the loss \eqref{eq:dual-Rayleighian-learning} evaluated with $\mathcal F_*$ in place of $\mathcal F_\theta$, and let $D_{\Psi^*(\z,\cdot)}(\xi,\eta)=\Psi^*(\z,\xi)-\Psi^*(\z,\eta)-\langle\xi-\eta,\partial_\xi\Psi^*(\z,\eta)\rangle$ be the Bregman divergence of $\Psi^*(\z,\cdot)$. Then
\begin{equation}\label{eq:bregman-gap}
J_{\mathrm{ED}}(\theta)-J_{\mathrm{ED}}(*)=\int_{t_1}^{t_2}D_{\Psi^*(\z(t),\cdot)}\bigl(\xi_\theta(t),\xi_*(t)\bigr)\,\dd t\;\ge\;0,
\end{equation}
and $J_{\mathrm{ED}}(*)=-\int_{t_1}^{t_2}\Psi(\z,\dot\z)\,\dd t$ is the lower bound of \eqref{eq:dual-Rayleighian-learning}. Equality holds in \eqref{eq:bregman-gap} if and only if $\partial_\xi\Psi^*(\z(t),\xi_\theta(t))=\partial_\xi\Psi^*(\z(t),\xi_*(t))=\dot\z(t)$ for almost every $t$, that is, if and only if the candidate force induces the observed rate. If $\Psi^*(\z,\cdot)$ is strictly convex on the force space, after quotienting out the directions along which it is constant, this is equivalent to $\xi_\theta=\xi_*$ in that space for almost every $t$.
\end{proposition}

\begin{proof}
By the chain rule, $J_{\mathrm{ED}}(\theta)=\int_{t_1}^{t_2}[\Psi^*(\z,\xi_\theta)-\langle\xi_\theta,\dot\z\rangle]\,\dd t$. Subtracting the same expression at $\theta=*$ and inserting $\dot\z=\partial_\xi\Psi^*(\z,\xi_*)$ leaves the Bregman divergence of the convex function $\Psi^*(\z,\cdot)$, which is nonnegative. It vanishes exactly when $\xi_\theta$ minimizes the convex function $\xi\mapsto\Psi^*(\z,\xi)-\langle\xi,\dot\z\rangle$, of which $\xi_*$ is a minimizer, that is, when $\partial_\xi\Psi^*(\z,\xi_\theta)=\dot\z$; under strict convexity the minimizer is unique. At $\theta=*$ the Fenchel--Young inequality holds with equality, which gives the value of $J_{\mathrm{ED}}(*)$.
\end{proof}

We now specialize the learning principle to the linear Fokker--Planck equation, where the diffusion coefficient is prescribed and the external potential is unknown. The state is the density, the candidate free energy and chemical potential are $\mathcal F_\theta[\rho]=\int_{\R^d}(\varepsilon\rho\ln\rho+\rho\psi_\theta)\,\dd\x$ and $\mu_\theta=\varepsilon(\ln\rho+1)+\psi_\theta$, and $\Psi_\rho^*(-\mu_\theta)=\tfrac12\E_\rho[|\nabla\mu_\theta|^2]$ by \eqref{eq:Psi-FP}. Along an observed density curve $\rho(t)$, \eqref{eq:dual-Rayleighian-learning} becomes the population ED loss
\begin{equation}\label{eq:ED-residual-sign-no-velocity}
J_{\mathrm{ED}}(\theta)
=
\mathcal F_\theta[\rho(t_2)]
-\mathcal F_\theta[\rho(t_1)]
+\frac12\int_{t_1}^{t_2}
\E_\rho\bigl[|\nabla\mu_\theta|^2\bigr]\,\dd t .
\end{equation}
The first-order optimality condition of \eqref{eq:ED-residual-sign-no-velocity} has a simple interpretation. Let $\varphi_j=\partial_{\theta_j}\psi_\theta$, so that $\partial_{\theta_j}\nabla\mu_\theta=\nabla\varphi_j$ under sufficient regularity. Differentiating the loss with respect to $\theta_j$, writing the energy increment as a time integral, and integrating by parts in space, we obtain
\begin{equation}\label{eq:ED-first-order}
\frac{\partial J_{\mathrm{ED}}}{\partial\theta_j}
=\int_{t_1}^{t_2}\int_{\mathbb R^d}
\varphi_j\bigl(\partial_t\rho-\nabla\cdot(\rho\nabla\mu_\theta)\bigr)\,\dd\x\,\dd t .
\end{equation}
The first-order optimality condition $\partial J_{\mathrm{ED}}/\partial\theta_j=0$ is thus the time-integrated weak form of the Fokker--Planck equation, with test functions $\varphi_j=\partial_{\theta_j}\psi_\theta$ determined by the parameterization of the free energy. 
This observation is closely related to the self-test approach of \cite{gao2024selftest}, which first identifies suitable parameter-dependent test functions and then exploits the resulting symmetry of the weak formulation to construct a variational loss, rather than minimizing squared weak residuals; the resulting loss is equivalent to the population ED loss \eqref{eq:ED-residual-sign-no-velocity}.

\begin{remark}[Relation to Action Matching and DICE]\label{rem:dice-principle}
If the observed density $\rho(t)$ is generated by the gradient flow $\partial_t\rho=\nabla\cdot(\rho\nabla\mu)$, where $\mu$ is the chemical potential associated with the true free energy, then, by Proposition~\ref{prop:bregman-gap}, \eqref{eq:ED-residual-sign-no-velocity} equals $\frac12\int_{t_1}^{t_2}\int\rho|\nabla\mu_\theta-\nabla\mu|^2\,\dd\x\,\dd t$ up to a constant independent of $\theta$. This squared mismatch is the action gap of Action Matching \cite{neklyudov2023action}, with the candidate velocity potential restricted to $\xi=-\mu_\theta$. Action Matching starts from this mismatch and uses the continuity equation to eliminate the unknown reference velocity; for costs that are strictly convex in the velocity, its action gap is likewise an integrated Bregman divergence \cite[Proposition~B.2]{neklyudov2023action}. A closely related approach is the Discrete Inverse Continuity Equation (DICE) \cite{blickhan2025dice}, whose continuous variational formulation $\mathcal J_{\rm DICE}(\xi)=\int_{t_1}^{t_2}\bigl[\Psi_\rho^*(\xi)-\langle\xi,\partial_t\rho\rangle\bigr]\dd t$, with the Wasserstein dual dissipation \eqref{eq:Psi-FP}, is the time-integrated Fenchel--Young gap without the primal dissipation, which is independent of $\xi$; by the chain rule, $\mathcal J_{\rm DICE}(-\mu_\theta)$ coincides with \eqref{eq:ED-residual-sign-no-velocity}.

The three formulations therefore share the same convex duality but differ in what is parameterized. Action Matching and DICE seek a general time-dependent velocity potential whose gradient generates the observed marginal evolution. Such a potential exists for any sufficiently regular curve of marginals, even when the underlying dynamics is not a gradient flow, so these methods recover the population dynamics rather than the underlying free energy. Our formulation restricts the dual variable to the chemical potential of a single time-independent free energy under a prescribed dissipation structure.

\end{remark}

\subsection{Variational losses for particle snapshots}
\label{sec:ED-unsquared}
In this subsection, we construct variational losses from particle snapshots. The free energy of each snapshot is evaluated as $\mathcal F_\theta[\hat\rho^n]=\E_{\hat\rho^n}[\psi_\theta+\varepsilon\log\hat\rho^n_h]$. For simplicity, we discretize the time integral in $J_{\mathrm{ED}}$ \eqref{eq:ED-residual-sign-no-velocity} by the left-endpoint rule on each interval for the discussion in this section, while the numerical experiments employ the trapezoidal rule, which requires essentially no additional cost. Averaging over the $N_t$ intervals gives the ED loss
\begin{equation}\label{eq:ED-loss-unsq-final}
\mathcal L_{\mathrm{ED}}(\theta)
=
\frac1{N_t}\sum_{n=0}^{N_t-1}
\left(
\mathcal F_\theta[\hat\rho^{n+1}]
-\mathcal F_\theta[\hat\rho^n]
+\frac{\Delta t}{2}\E_{\hat\rho^n}\bigl[|\nabla\psi_\theta+\varepsilon\widehat{\nabla\log\rho^n}|^2\bigr]
\right).
\end{equation}
Since the entropy term $\varepsilon\E_{\hat\rho^n}[\log\hat\rho^n_h]$
and the squared-score term
$\frac{\varepsilon^2}{2}\E_{\hat\rho^n}[|\widehat{\nabla\log\rho^n}|^2]$
are independent of $\theta$, the estimated score enters the minimization
only through the cross term
$\varepsilon\E_{\hat\rho^n}[\nabla\psi_\theta\cdot\widehat{\nabla\log\rho^n}]$.

The score dependence can be eliminated through integration by parts. At the population level, $\E_\rho[\nabla\psi_\theta\cdot\nabla\log\rho]=\int_{\R^d}\nabla\psi_\theta\cdot\nabla\rho\,\dd\x=-\E_\rho[\Delta\psi_\theta]$, assuming sufficient regularity and decay at infinity. We therefore replace the cross term by the Laplacian of the candidate potential, drop the terms independent of $\theta$, and approximate the expectations by particle averages, which yields the score-free ED loss
\begin{equation}\label{eq:score-free-discrete}
\begin{aligned}
\mathcal L_{\mathrm{ED}}^{\mathrm{sf}}(\theta)
=\frac1{N_t}\sum_{n=0}^{N_t-1}\Bigl[
&\E_{\hat\rho^{n+1}}[\psi_\theta]
-\E_{\hat\rho^n}[\psi_\theta] +\frac{\Delta t}{2}\E_{\hat\rho^n}
\bigl[|\nabla\psi_\theta|^2-2\varepsilon\Delta\psi_\theta\bigr]
\Bigr].
\end{aligned}
\end{equation}
The score-free loss requires neither velocity reconstruction nor density or score estimation. Every term can be evaluated directly from particle snapshots, with the derivatives of $\psi_\theta$ computed by automatic differentiation for smooth parameterizations. The score-free formulation trades score estimation for the evaluation of the Laplacian of the candidate potential, which requires higher regularity and can be computationally expensive in high dimensions. %

\begin{remark}[Connections to existing quadratic losses]\label{rem:selftest-correspondence}
Quadratic losses of the form \eqref{eq:ED-loss-unsq-final} and \eqref{eq:score-free-discrete} have also been derived from other perspectives. The score-free ED loss \eqref{eq:score-free-discrete} is equivalent to the trajectory-free self-test loss \cite{wei2026unlabeled} for external-potential learning under the same time quadrature, up to normalization. For interaction potentials, the same quadratic structure arises from the expected negative log-likelihood ratio of the diffusion process \cite{lang2022learning} and from a squared force mismatch combined with the weak formulation of the PDE \cite{carrillo2025nonlocal}, the latter also accommodating general internal energies $H(\rho)$. Entropic Action Matching \cite[Proposition~3.2]{neklyudov2023action} with $s_t=-\psi_\theta$ and $\sigma_t^2=2\varepsilon$ also reduces to the continuum score-free ED loss. Our derivation from the energy--dissipation structure extends beyond quadratic dissipation potentials, as illustrated by the reaction dissipation in Section~\ref{sec:numerics-two-state}.
\end{remark}

\subsection{Variational analysis of the population 
and empirical losses}
\label{sec:linear-cond}\label{sec:linear-normal}\label{sec:linear-errors}

In this subsection, we analyze the velocity-matching
loss \eqref{eq:vel_discrete}, the ED loss
\eqref{eq:ED-loss-unsq-final}, and its score-free variant
\eqref{eq:score-free-discrete} from the perspective of
variational approximation. At the population level, the direct velocity-matching formulation
is related to the ED formulation by the chain rule,
and the latter to its score-free variant by integration
by parts. The three formulations therefore define
the same variational problem, up to normalization and
parameter-independent constants.
We take the population ED loss $J_{\mathrm{ED}}$ on an observation window
$[a,b]$, divided by $T=b-a$, as the reference functional
$J_{[a,b]}$, and denote the three correspondingly normalized
empirical losses by $\widehat J_k$,
$k\in\{\mathrm{vel},\mathrm{ED},\mathrm{sf}\}$.
We first characterize the population problem and its
dependence on the hypothesis class and the observed data
distribution. We then study the consistency and stability
of its empirical approximations. Finally, we examine
the boundedness from below of the empirical losses and compare
the squared and unsquared ED formulations.

\subsubsection{Population variational problem}
\label{sec:landscape-population}

We consider a parameterized hypothesis class $\{\psi_\theta:\theta\in\Theta\}$ for the unknown potential, with $\Theta\subseteq\R^p$. Typical examples include finite-dimensional linear spaces spanned by prescribed basis functions, such as piecewise polynomials 
\cite{bongini2017inferring,lu2022learning,lang2022learning,lu2021learning,lu2019nonparametric},
finite-dimensional subspaces of reproducing kernel Hilbert spaces, as
in the kernel methods of \cite{bonalli2026nonparametric,hu2026structure}
and in Gaussian process regression \cite{feng2024learning}, and neural
networks
\cite{bunne2022proximal,yu2021onsagernet,huang2022variational,terpin2024learning},
which are used in our numerical experiments.
For an observation window $[a,b]$ of length $T=b-a$,
we define the occupation density
$\bar\rho_{[a,b]}=\frac1T\int_a^b\rho(\cdot,t)\,\dd t$.
Taking $[t_1,t_2]=[a,b]$ in \eqref{eq:dual-Rayleighian-learning} and dividing $J_{\mathrm{ED}}$ by $T$ gives the normalized population ED loss
\begin{equation}\label{eq:occupation-density}
J_{[a,b]}(\theta)=\frac1T\Bigl(
\mathcal F_\theta[\rho(b)]-\mathcal F_\theta[\rho(a)]
+\frac12\int_a^b\E_\rho[|\nabla\mu_\theta|^2]\,\dd t
\Bigr).
\end{equation}
Let $\mathcal H=L^2(\bar\rho_{[a,b]};\R^d)$ be the weighted Hilbert space
with inner product $\langle u,w\rangle_{\mathcal H}
=\int_{\R^d}\bar\rho_{[a,b]}\,u\cdot w\,\dd\x$.
Write $G_\theta=\nabla\psi_\theta$ and $G_*=\nabla\psitrue$, and assume
$G_*\in\mathcal H$ and $\mathcal H_\Theta
=\{G_\theta:\theta\in\Theta\}\subset\mathcal H$.
The following proposition characterizes the population
variational problem as a best approximation problem
over $\mathcal H_\Theta$ and establishes identifiability.

\begin{proposition}[Population landscape]
\label{prop:population-landscape}
Under the assumptions of Proposition~\ref{prop:bregman-gap}, let the true potential $\psitrue$ be time-independent.
For every $\theta\in\Theta$,
\begin{equation}\label{eq:occupation-mismatch}
J_{[a,b]}(\theta)-J_{[a,b]}(*)
=\tfrac12\|G_\theta-G_*\|_{\mathcal H}^2
=\frac12\int_{\R^d}\bar\rho_{[a,b]}\,
|\nabla\psi_\theta-\nabla\psitrue|^2\,\dd\x,
\end{equation}
where $J_{[a,b]}(*)$ denotes the population loss
evaluated at $\psitrue$, which need not belong to
the hypothesis class.
If $G_*\in\mathcal H_\Theta$, the minimizers are
exactly the parameters $\theta$ with $G_\theta=G_*$ in $\mathcal H$.
If, in addition, $\psi_\theta-\psitrue\in W^{1,1}_{\rm loc}(\R^d)$
for such a minimizer, then $\psi_\theta-\psitrue$ is constant
on each connected open set on which
$\bar\rho_{[a,b]}>0$ almost everywhere; that is, the potential
is identified there up to an additive constant.
\end{proposition}

\begin{proof}
By \eqref{eq:Psi-FP} and \eqref{eq:bregman-gap}, the excess loss at time $t$ is 
$\frac12\E_{\rho(t)}[|G_\theta-G_*|^2]$, since the
entropy contribution cancels in $\mu_\theta-\mu$.
Averaging over $[a,b]$ gives
\eqref{eq:occupation-mismatch}.
The excess loss vanishes exactly when
$G_\theta=G_*$ in $\mathcal H$.
On an open set where $\bar\rho_{[a,b]}>0$
almost everywhere, the weak gradient of
$\psi_\theta-\psitrue$ then vanishes almost everywhere,
so the difference is constant on each connected
such set.
\end{proof}

In general, $\mathcal H_\Theta$ is neither closed
nor convex in $\mathcal H$, so the existence of
a population minimizer is not guaranteed.
In the following analysis, we use $\theta^\dagger$ to denote a population minimizer, when it exists. If $G_*\notin\mathcal H_\Theta$, the restriction to
$\mathcal H_\Theta$ leaves a positive approximation
error $\|G_{\theta^\dagger}-G_*\|_{\mathcal H}$. We next examine the local stability of population
minimizers. Suppose that $\theta^\dagger$ is an interior
minimizer of $J_{[a,b]}$ and that the map
$\theta\mapsto G_\theta\in\mathcal H$ is twice
continuously differentiable. The Hessian at
$\theta^\dagger$ is given by
\begin{equation}\label{eq:population-hessian}
(H_{[a,b]}^\dagger)_{ij}
=\langle\partial_{\theta_i}G_{\theta^\dagger},
\partial_{\theta_j}G_{\theta^\dagger}\rangle_{\mathcal H}
+\langle G_{\theta^\dagger}-G_*,
\partial^2_{\theta_i\theta_j}G_{\theta^\dagger}\rangle_{\mathcal H}.
\end{equation}
The second term vanishes for a linear parameterization
or when the approximation error is zero.
In either case, the Hessian reduces to the Gauss--Newton
matrix. Positive definiteness of $H_{[a,b]}^\dagger$ ensures local quadratic
growth of the loss around $\theta^\dagger$.

For a linear parameterization, in contrast, a population
minimizer always exists.

\begin{corollary}[Linear parameterization]
\label{cor:population-linear}
Let $\psi_\theta=\sum_{j=1}^p\theta_j\phi_j$ with unconstrained
coefficients $\theta\in\R^p$. Then a population minimizer
$\theta^\dagger$ exists, and $G_{\theta^\dagger}$ is
the orthogonal projection of $G_*$ onto
$\operatorname{span}\{\nabla\phi_j\}$ in $\mathcal H$,
whether or not the true potential is representable.
The Hessian of $J_{[a,b]}$ is the population Gram matrix
$M_{ij}=\langle\nabla\phi_i,\nabla\phi_j\rangle_{\mathcal H}$.
The minimizer is unique in the parameter space if and
only if $M$ is positive definite, or equivalently,
the gradients $\nabla\phi_j$ are linearly independent
in $\mathcal H$.
\end{corollary}

\begin{proof}
Here $\mathcal H_\Theta=\operatorname{span}\{\nabla\phi_j\}$ is a
finite-dimensional, hence closed, subspace of $\mathcal H$, so by
\eqref{eq:occupation-mismatch} and the projection theorem the
minimizers are the parameters whose gradient is the orthogonal
projection of $G_*$. The Hessian follows from
\eqref{eq:population-hessian}, and the coefficients of the
projection are unique if and only if the $\nabla\phi_j$ are
linearly independent, that is, if and only if their Gram matrix
$M$ is positive definite.
\end{proof}

The condition $M\succ0$ is analogous to the coercivity conditions
used to establish identifiability and stability in
interaction-kernel learning
\cite{lu2022learning,li2021identifiability}.

\begin{remark}[Role of the observation window]
\label{rem:observation-window}
Through the occupation density $\bar\rho_{[a,b]}$,
the observation window can change both the best
approximation, when $G_*\notin\mathcal H_\Theta$, and the
conditioning of the population problem.
When the Hessian \eqref{eq:population-hessian} reduces to the
Gram matrix of the tangent gradients
$\partial_{\theta_j}G_{\theta^\dagger}$ in $\mathcal H$,
occupation densities that are positive almost everywhere
on the same domain yield, for fixed tangent gradients,
Hessians with the same kernel but
potentially very different conditioning.
Even at equilibrium, a positive Gibbs density
$\rho_\infty\propto e^{-\psitrue/\varepsilon}$
identifies the potential up to an additive constant,
but assigns exponentially small weight to
high-potential regions.
Transient observations may therefore provide important
information about regions of the energy landscape that
receive little weight near equilibrium.
\end{remark}

\subsubsection{Empirical approximation}
\label{sec:landscape-discretization}\label{sec:landscape-reconstruction}

Having fixed the hypothesis class, we now examine how the population
variational problem is approximated by the three empirical losses.
Although these losses are equivalent at the population level, their
empirical approximations differ because of sampling, temporal
quadrature, and field reconstruction; for interaction kernels, the
sampling and discretization errors of individual estimators have been
analyzed in \cite{lu2022learning,lang2022learning,carrillo2025nonlocal}.

Suppose that $N$ unpaired samples from $\rho(\cdot,t^n)$ are available at times $t^n=a+n\Delta t$, $n=0,\ldots,N_t$, with $T=b-a=N_t\Delta t$, and let $\vhat$ and $\scorehat$ be the velocity and score fields used in the losses, exact or reconstructed. We introduce the notation
\[
\overline{\E}[f]=\frac1{N_t}\sum_{n=0}^{N_t-1}\E_{\hat\rho^n}[f(\cdot,t^n)],
\qquad
\bar g(f)=\frac1T\bigl(\E_{\hat\rho^{N_t}}[f]-\E_{\hat\rho^0}[f]\bigr)
\]
for the particle and time average and the normalized endpoint increment, respectively. After dividing the velocity-matching loss \eqref{eq:vel_discrete} by $2$ and the two ED losses \eqref{eq:ED-loss-unsq-final} and \eqref{eq:score-free-discrete} by $\Delta t$, and dropping additive constants independent of $\theta$, we obtain the normalized empirical losses
\begin{equation}\label{eq:normalized-objectives}
\begin{aligned}
& \widehat J_{\rm vel}(\theta) = \overline{\E}\bigl[\tfrac12|\nabla\psi_\theta|^2+\nabla\psi_\theta\cdot(\vhat+\varepsilon\scorehat)\bigr],\\
& \widehat J_{\rm ED}(\theta) = \bar g(\psi_\theta)+\overline{\E}\bigl[\tfrac12|\nabla\psi_\theta|^2+\varepsilon\nabla\psi_\theta\cdot\scorehat\bigr],\\
& \widehat J_{\rm sf}(\theta) = \bar g(\psi_\theta)+\overline{\E}\bigl[\tfrac12|\nabla\psi_\theta|^2-\varepsilon\Delta\psi_\theta\bigr].
\end{aligned}
\end{equation}
Hence, for any parameterization with twice continuously differentiable candidates,
\begin{equation}\label{eq:objective-differences}
\widehat J_{\rm ED}(\theta)-\widehat J_{\rm vel}(\theta)=\bar D(\psi_\theta),
\qquad
\widehat J_{\rm sf}(\theta)-\widehat J_{\rm ED}(\theta)=-\varepsilon\bar I(\psi_\theta),
\end{equation}
where $\bar D(f)=\bar g(f)-\overline{\E}[\nabla f\cdot\vhat]$ and $\bar I(f)=\overline{\E}[\nabla f\cdot\scorehat+\Delta f]$ measure the errors of the chain rule and of the integration-by-parts identity on the data. With $\vhat=\vtrue+e_v$ and $\scorehat=\nabla\log\rho+e_s$, they split into discretization and reconstruction errors,
\begin{equation}\label{eq:three_errors}
\bar D(f)=\bar r_0(f)-\overline{\E}[\nabla f\cdot e_v],
\qquad
\bar I(f)=\bar I_0(f)+\overline{\E}[\nabla f\cdot e_s],
\end{equation}
where $\bar r_0$ and $\bar I_0$ are the discretization errors, obtained with exact fields. The error $\bar r_0$ of the chain rule contains sampling and temporal quadrature errors, whereas $\bar I_0$ is solely a sampling error. Both may be nonzero even when the velocity and the score are known exactly.

We next examine how these differences between the empirical losses affect their minimizers. To make this relation explicit, we consider a linear parameterization $\psi_\theta=\theta^\top\Phi$ with unconstrained coefficients $\theta\in\R^p$, where $\Phi=(\phi_1,\ldots,\phi_p)^\top$ and $\phi_j\in C^2(\R^d)$. Let $\nabla\Phi\in\R^{p\times d}$ be the Jacobian of $\Phi$, let $\bar g$, $\bar D$, $\bar I$, $\bar r_0$, and $\bar I_0$ act on $\Phi$ componentwise, and define the population and empirical Gram matrices
\begin{equation}\label{eq:gram-main}
M=\int_{\R^d}\bar\rho_{[a,b]}\,\nabla\Phi\,\nabla\Phi^\top\,\dd\x,
\qquad
\bar M=\overline{\E}\bigl[\nabla\Phi\,\nabla\Phi^\top\bigr]\succeq0.
\end{equation}

\begin{proposition}[Comparison of empirical losses and minimizers]\label{prop:empirical-landscape}\label{prop:discretization-errors}\label{prop:linear-normal}\label{prop:comparison-identities}
Let $\psi_\theta=\theta^\top\Phi$ with $\theta\in\R^p$ and $\phi_j\in C^2(\R^d)$, and let $k\in\{\mathrm{vel},\mathrm{ED},\mathrm{sf}\}$.
\begin{enumerate}
\item[(i)] The three losses \eqref{eq:normalized-objectives}, evaluated on the same particles with the same time rule, have the form $\widehat J_k(\theta)=\tfrac12\theta^\top\bar M\theta+\bar c_k^\top\theta$, with a common Hessian $\bar M$ that does not depend on the velocity and score fields, and
\begin{equation}\label{eq:estimator-differences}
\bar c_{\rm ED}-\bar c_{\rm vel}=\bar D(\Phi),\qquad
\bar c_{\rm sf}-\bar c_{\rm ED}=-\varepsilon\bar I(\Phi).
\end{equation}
\item[(ii)] If $\bar M\succ0$, the minimizers are $\hat\theta_k=-\bar M^{-1}\bar c_k$, so that $\hat\theta_{\rm vel}-\hat\theta_{\rm ED}=\bar M^{-1}\bar D(\Phi)$ and $\hat\theta_{\rm ED}-\hat\theta_{\rm sf}=-\varepsilon\bar M^{-1}\bar I(\Phi)$.
\end{enumerate}
\end{proposition}

\begin{proof}
(i) follows from \eqref{eq:normalized-objectives} and \eqref{eq:objective-differences}, and (ii) from the normal equations.
\end{proof}

Proposition~\ref{prop:empirical-landscape} compares the three empirical minimizers with one another. To study their accuracy as approximations of the population minimizer $\theta^\dagger$, suppose that $M\succ0$ and $\bar M\succ0$. By \eqref{eq:occupation-mismatch}, the population loss is $\tfrac12\theta^\top M\theta+c^\top\theta$ up to a constant, with $c=-\int_{\R^d}\bar\rho_{[a,b]}\nabla\Phi\,\nabla\psitrue\,\dd\x$. Subtracting the normal equations $M\theta^\dagger=-c$ and $\bar M\hat\theta_k=-\bar c_k$ gives
\begin{equation}\label{eq:error-amplification}
\hat\theta_k-\theta^\dagger
=-\bar M^{-1}\bigl[(\bar M-M)\theta^\dagger+(\bar c_k-c)\bigr]
=-\bar M^{-1}\,\nabla_\theta\widehat J_k(\theta^\dagger).
\end{equation}
In the spirit of the first Strang lemma \cite{ciarlet1978finite},
\eqref{eq:error-amplification} separates consistency from stability: the consistency error $(\bar M-M)\theta^\dagger+(\bar c_k-c)$, which
collects the perturbations of the bilinear form and of the linear
functional, is amplified by at most
$1/\lambda_{\min}(\bar M)$ in the Euclidean norm. Since
$G_{\theta^\dagger}$ is the orthogonal projection of $G_*$ in
$\mathcal H$, the errors of the two approximation steps add up,
$\|G_{\hat\theta_k}-G_*\|_{\mathcal H}^2=\|G_{\theta^\dagger}-G_*\|_{\mathcal H}^2+(\hat\theta_k-\theta^\dagger)^\top M(\hat\theta_k-\theta^\dagger)$. The term $(\bar M-M)\theta^\dagger$ is common to the three estimators,
while the differences between their estimation errors arise solely from differences in the linear coefficients $\bar c_k$. Thus, even when the differences in \eqref{eq:estimator-differences} vanish and the three empirical minimizers coincide, their common minimizer may still differ from the population minimizer $\theta^\dagger$ due to the remaining approximation errors.

If the true potential is representable, $\nabla\psitrue=\nabla\psi_{\theta^*}$, one can take $\theta^\dagger=\theta^*$. The force balance $\vtrue+\varepsilon\nabla\log\rho=-\nabla\psitrue$ holds at every particle, so $\bar M\theta^*=-\overline{\E}[\nabla\Phi\,(\vtrue+\varepsilon\nabla\log\rho)]$, and \eqref{eq:three_errors} and \eqref{eq:estimator-differences} give
\begin{equation}\label{eq:gradient-perturbations}
\begin{aligned}
& \nabla_\theta\widehat J_{\rm vel}(\theta^*) =\overline{\E}[\nabla\Phi\,e_v]+\varepsilon\,\overline{\E}[\nabla\Phi\,e_s],\\
&\nabla_\theta\widehat J_{\rm ED}(\theta^*) =\bar r_0(\Phi)+\varepsilon\,\overline{\E}[\nabla\Phi\,e_s],\\
& \nabla_\theta\widehat J_{\rm sf}(\theta^*) =\bar r_0(\Phi)-\varepsilon\bar I_0(\Phi).
\end{aligned}
\end{equation}
The gradient decomposition \eqref{eq:gradient-perturbations} also holds for nonlinear
parameterizations, with $\Phi$ replaced by the tangent
functions $\partial_\theta\psi_{\theta^*}$.

In the absence of reconstruction errors, $\theta^*$ minimizes the empirical
loss of direct velocity matching, uniquely if $\bar M\succ0$, while the two ED losses still involve discretization errors arising from the chain rule and integration by parts, as shown in
\eqref{eq:gradient-perturbations}.
In practice, however, the reconstruction errors can be substantial, particularly for the velocity field.
Equation~\eqref{eq:gradient-perturbations} shows that
the reconstruction errors are averaged against the basis gradients, with the score error further weighted by $\varepsilon$. The velocity and score reconstruction errors can contribute
differently to the recovery error. The OT velocity of
Section~\ref{sec:velocity-level} carries a displacement
error amplified by $1/\Delta t$. As shown in
Figure~\ref{fig:motivating_example}, the reconstructed
velocity exhibits systematic deviations from the true
velocity, while the KDE score oscillates around the true
score. These oscillations tend to cancel when averaged
against the basis gradients, resulting in a smaller
contribution from the score error.
For the double-well data in the motivating example, the velocity reconstruction
error dominates the error of direct velocity matching. The two ED losses share the discretization error
$\bar r_0(\Phi)$, and their relative accuracy depends
on the contributions of
$\varepsilon\overline{\E}[\nabla\Phi\,e_s]$ and
$-\varepsilon\bar I_0(\Phi)$ to the recovery error.
Both contributions are problem- and data-dependent.

\begin{remark}[Squared ED loss]\label{rem:squared-gradient}
The squared ED loss \eqref{eq:ED-loss-squared} can be analyzed in a similar way. Indeed, one can show that the reconstructed velocity enters the interval residual only through a term independent of $\theta$: $R_n(\theta)=A_n(\theta)+\frac{\Delta t}{2}\E_{\hat\rho^n}[|\vhat^n|^2]$, where $A_n$ is the $n$th term of the sum in the ED loss \eqref{eq:ED-loss-unsq-final}. Hence $\nabla_\theta\mathcal L_{\mathrm{ED}}^{\mathrm{sq}}=\frac{2}{N_t}\sum_nR_n\nabla_\theta A_n$, and at a representable $\theta^*$, $\nabla_\theta\mathcal L_{\mathrm{ED}}^{\mathrm{sq}}(\theta^*)
=\frac{2\Delta t}{N_t}\sum_{n=0}^{N_t-1}R_n(\theta^*)\,d_n,$
where $d_n$ is the contribution of the $n$th interval to $\nabla_\theta\widehat J_{\rm ED}(\theta^*)=\frac1{N_t}\sum_nd_n$ in \eqref{eq:gradient-perturbations}. The velocity reconstruction error therefore only reweights the chain-rule and score errors of the individual intervals, through the scalars $R_n(\theta^*)$, instead of contributing a term $\overline{\E}[\nabla\Phi\,e_v]$ as in direct velocity matching. Under a linear parameterization, the Hessian at $\theta^*$ is $\frac{2\Delta t}{N_t}\sum_n\bigl[R_n(\theta^*)\,\bar M_n+\Delta t\,d_nd_n^\top\bigr]$, where $\bar M_n$ is the contribution of the $n$th interval to $\bar M=\frac1{N_t}\sum_n\bar M_n$. When the $R_n(\theta^*)$ are positive and the first term dominates, the squared ED loss thus acts near $\theta^*$, up to a constant factor, as an ED loss with interval weights $R_n(\theta^*)$. This is consistent with the weaker dependence on the OT regularization observed in Figure~\ref{fig:bias_sweep}, compared with direct velocity matching. %
\end{remark}

As the number of particles increases and the observation
spacing decreases, the empirical minimizers converge
provided that the spatial and temporal quadratures are
consistent, the population problem is coercive, and the
relevant reconstruction errors vanish when averaged
against the basis gradients. More precisely, we have the following result.

\begin{proposition}[Convergence of the empirical minimizers]
\label{prop:linear-convergence}
Let $\psi_\theta=\theta^\top\Phi$ with
$\theta\in\R^p$ and $M\succ0$, and let
$\bar c_0=-\overline{\E}[\nabla\Phi\,\nabla\psitrue]$ be the linear
coefficient of $\widehat J_{\rm vel}$ with exact fields. Assume that
the spatial and temporal quadratures are consistent on a fixed window
$[a,b]$, in the sense that $\bar M\to M$, $\bar c_0\to c$,
$\bar r_0(\Phi)\to0$, and $\bar I_0(\Phi)\to0$ in probability as
$N\to\infty$ and $\Delta t\to0$.  For $k\in\{\mathrm{vel},\mathrm{ED},\mathrm{sf}\}$, assume additionally that
$\overline{\E}[\nabla\Phi\,e_v]\to0$ in probability
if $k=\mathrm{vel}$, and
$\overline{\E}[\nabla\Phi\,e_s]\to0$ in probability
if $k\in\{\mathrm{vel},\mathrm{ED}\}$.
Then $\widehat J_k$ converges in probability to
$\tfrac12\theta^\top M\theta+c^\top\theta$ uniformly
on compact subsets of the parameter space. Moreover, $\mathbb P(\bar M\succ0)\to1$, so that $\widehat J_k$ has a unique minimizer
$\hat\theta_k=-\bar M^{-1}\bar c_k$ with probability
tending to one, and $\hat\theta_k\to\theta^\dagger$ in probability.
\end{proposition}

\begin{proof}
By the definitions of $\bar c_0$, $e_v$, and $e_s$,
we have $\bar c_{\rm vel}=\bar c_0+\overline{\E}[\nabla\Phi\,e_v]+\varepsilon\overline{\E}[\nabla\Phi\,e_s]$,
and \eqref{eq:three_errors} and \eqref{eq:estimator-differences} give
$\bar c_{\rm ED}=\bar c_0+\bar r_0(\Phi)+\varepsilon\overline{\E}[\nabla\Phi\,e_s]$
and $\bar c_{\rm sf}=\bar c_0+\bar r_0(\Phi)-\varepsilon\bar I_0(\Phi)$,
so $\bar c_k\to c$ in each of the three cases. Together with
$\bar M\to M$ and Proposition~\ref{prop:empirical-landscape}(i), this
gives the uniform convergence on compact sets, since
$\sup_{|\theta|\le R}\bigl|\widehat J_k(\theta)-\tfrac12\theta^\top M\theta-c^\top\theta\bigr|\le\tfrac{R^2}{2}\|\bar M-M\|+R\,|\bar c_k-c|$
for every $R>0$. Since $M\succ0$ and
$\bar M\to M$, we have $\mathbb P\bigl(\lambda_{\min}(\bar M)\ge\tfrac12\lambda_{\min}(M)\bigr)\to1$,
and hence $\mathbb P(\bar M\succ0)\to1$. On the former event,
\eqref{eq:error-amplification} gives
$|\hat\theta_k-\theta^\dagger|\le2\lambda_{\min}(M)^{-1}\bigl(\|\bar M-M\|\,|\theta^\dagger|+|\bar c_k-c|\bigr)$,
which tends to zero in probability.
\end{proof}

For a nonlinear parameterization, such as a neural network, the empirical losses are generally nonconvex in $\theta$, and the above analysis no longer applies. Convergence of empirical minimizers can instead be studied through $\Gamma$-convergence
of the empirical functionals together with compactness of near-minimizers
\cite{bongini2017inferring}.

\subsubsection{Lower bounds of the empirical losses}
\label{sec:empirical-boundedness}\label{sec:squared-vs-unsquared}

The analysis above assumes the existence of empirical minimizers.
A more basic question is whether the empirical losses remain bounded
below, as the population loss is by the Fenchel--Young inequality.
Completing the square in \eqref{eq:normalized-objectives} shows that
$\widehat J_{\rm vel}(\theta)\ge
-\tfrac12\overline{\E}[|\vhat+\varepsilon\scorehat|^2]$
for any hypothesis class.
By \eqref{eq:objective-differences}, the ED loss adds
$\bar D(\psi_\theta)$, which replaces the cross term
$\overline{\E}[\nabla\psi_\theta\cdot\vhat]$ by the endpoint
increment $\bar g(\psi_\theta)$, and its score-free variant adds
$-\varepsilon\bar I(\psi_\theta)$, which replaces
$\varepsilon\overline{\E}[\nabla\psi_\theta\cdot\scorehat]$
by the Laplacian term $-\varepsilon\overline{\E}[\Delta\psi_\theta]$.
The cross terms are controlled by the quadratic dissipation term
through the gradients of the candidate potential at the sampled
positions, whereas the endpoint increment and the Laplacian term
need not be controlled by these gradient values.
Eliminating the reconstructed fields therefore comes at the cost
of a potential loss of boundedness from below.

For a linear parameterization, all three empirical losses are
coercive if $\bar M\succ0$, which
Proposition~\ref{prop:linear-convergence} guarantees only with
probability tending to one. It is easy to show that $\bar M\succ0$ if and only if the basis gradients $\nabla\phi_1,\ldots,\nabla\phi_p$
are linearly independent when restricted to the sampled
positions entering the average $\overline{\E}$.
When $\bar M$ is singular, a parameter perturbation $\theta+tq$
with $q\in\ker\bar M$ and $t\in\R$ changes the quadratic loss
$\widehat J_k$ by $t\,q^\top\bar c_k$, so $\widehat J_k$ is bounded
below if and only if $\bar c_k\perp\ker\bar M$.
Equivalently, boundedness from below is the solvability condition
for the normal equations $\bar M\theta=-\bar c_k$, since
$\operatorname{range}\bar M=(\ker\bar M)^\perp$; a loss that is
bounded below thus attains its minimum.
For $q\in\ker\bar M$, the gradient $\nabla(q^\top\Phi)$ vanishes at
every particle entering the average, since
$\overline{\E}[|\nabla(q^\top\Phi)|^2]=q^\top\bar Mq=0$, and
\eqref{eq:normalized-objectives} gives
\[
q^\top\bar c_{\rm vel}=0,\qquad
q^\top\bar c_{\rm ED}=\bar g(q^\top\Phi),\qquad
q^\top\bar c_{\rm sf}=\bar g(q^\top\Phi)
-\varepsilon\overline{\E}[\Delta(q^\top\Phi)].
\]
Hence the velocity-matching loss remains bounded below, whereas
each ED loss is unbounded below whenever its linear term
$q^\top\bar c_k$ is nonzero for some $q\in\ker\bar M$, regardless of
the velocity and score reconstruction.

The same issue can be understood from the perspective of functional
inequalities. In the analysis of DICE
\cite{blickhan2025dice}, a Poincar\'e
inequality is used to control the linear term in the variational
loss. For empirical measures, however, a smooth function may have
vanishing gradients at all sampled positions while taking different
values there. The following proposition exhibits the resulting
unboundedness from below, together with an additional instability
associated with the sampled Laplacian, using a single $\tanh$ unit,
as contained in the neural networks of Section~\ref{sec:numerics}.

\begin{proposition}[Unboundedness from below of the empirical ED losses]\label{prop:tanh-unbounded}
Consider finitely many particle snapshots, fixed finite score estimates in \eqref{eq:ED-loss-unsq-final}, the left-endpoint or the trapezoidal rule, and a hypothesis class that contains the functions $\x\mapsto c\tanh(w\cdot\x+b)$ for all $c,b\in\R$ and $w\in\R^d$.
\begin{enumerate}
\item[(i)] If the empirical measures of the first and the last snapshot differ, then $\inf_\theta\mathcal L_{\mathrm{ED}}=\inf_\theta\mathcal L_{\mathrm{ED}}^{\mathrm{sf}}=-\infty$. If they coincide, $\mathcal L_{\mathrm{ED}}$ is bounded below.
\item[(ii)] For $\varepsilon>0$, there are candidates $\psi_m=\psi_{\theta_m}$ in the class with $\|\psi_m\|_\infty+\|\nabla\psi_m\|_\infty\to0$ and $\mathcal L_{\mathrm{ED}}^{\mathrm{sf}}(\theta_m)\to-\infty$ as $m\to\infty$, whether or not the endpoint measures coincide.
\end{enumerate}
\end{proposition}

\begin{proof}
Let $S$ be the set of distinct sampled positions,
$\nu=\hat\rho^{N_t}-\hat\rho^0$, and
$Q=\sum_n\omega_n\hat\rho^n$, where the dissipation quadrature
weights $\omega_n\ge0$ satisfy $\sum_n\omega_n=1$.
After telescoping,
\[
\mathcal L_{\mathrm{ED}}^{\mathrm{sf}}(\theta)
=\frac1{N_t}\int\psi_\theta\,\dd\nu+\Delta t\int\bigl(\tfrac12|\nabla\psi_\theta|^2-\varepsilon\Delta\psi_\theta\bigr)\,\dd Q.
\]
The ED loss $\mathcal L_{\mathrm{ED}}$ has the same endpoint term,
a nonnegative dissipation term, and a $\theta$-independent entropy
increment. Choose a unit vector $u$ such that the projections
$u\cdot\x$ of distinct points $\x\in S$ are distinct, which requires
excluding only finitely many hyperplanes.

(i) Suppose $\nu\ne0$. The projection of $\nu$ onto $u$ is a nonzero signed measure of total mass zero with finitely many atoms, so $r\mapsto\nu(\{u\cdot\x<r\})$ is piecewise constant and not identically zero. Hence there is a threshold $r$, different from all projections of $S$, with $B=\int\operatorname{sgn}(u\cdot\x-r)\,\dd\nu(\x)=-2\,\nu(\{u\cdot\x<r\})\ne0$.
Let $\psi_m(\x)=-m\operatorname{sgn}(B)\tanh\bigl(m(u\cdot\x-r)\bigr)$ and $\gamma=\min_{\x\in S}|u\cdot\x-r|>0$. Since $\mathrm{sech}^2t\le4e^{-2|t|}$, we have $|\nabla\psi_m|\le4m^2e^{-2m\gamma}$ and $|\Delta\psi_m|\le8m^3e^{-2m\gamma}$ on $S$, while $m^{-1}\int\psi_m\,\dd\nu\to-|B|$ as $m\to\infty$. Consequently, the dissipation terms of both losses remain bounded, and both losses tend to $-\infty$. If $\nu=0$, the endpoint term vanishes and $\mathcal L_{\mathrm{ED}}$ is bounded below by its entropy increment.

(ii) Fix $\x_0\in S$ with $Q(\{\x_0\})>0$ and let $\psi_m(\x)=m^{-3/2}\tanh\bigl(m\,u\cdot(\x-\x_0)-1\bigr)$ for $m\ge1$. With $t=m\,u\cdot(\x-\x_0)-1$, we have $\nabla\psi_m=m^{-1/2}\,\mathrm{sech}^2(t)\,u$ and $\Delta\psi_m=-2\sqrt m\,\mathrm{sech}^2(t)\tanh(t)$, so that $\|\psi_m\|_\infty\le m^{-3/2}$, $\|\nabla\psi_m\|_\infty\le m^{-1/2}$, and $\Delta\psi_m(\x_0)=2\sqrt m\,\mathrm{sech}^2(1)\tanh(1)\to\infty$.
At every other $\x\in S$ we have $u\cdot(\x-\x_0)\ne0$, so $|t|\to\infty$ linearly in $m$ and $\Delta\psi_m(\x)\to0$. Therefore $-\varepsilon\Delta t\int\Delta\psi_m\,\dd Q\to-\infty$, while the endpoint and gradient terms tend to zero.
\end{proof}

The above constructions demonstrate how the empirical losses can become unbounded below under neural network parameterizations. The numerical experiments in Section~\ref{sec:numerics-stability} show that this instability can occur during extended training. Proposition~\ref{prop:tanh-unbounded} also motivates imposing derivative bounds on the hypothesis class to restore the lower bound, analogous to Lipschitz regularization of probability divergences \cite{chen2025robust}. For the score-free ED loss, however, part~(ii) shows that a Lipschitz
bound alone is insufficient, and additional control of the Laplacian
is needed. The following proposition gives sufficient conditions
for both ED losses to be bounded below.

\begin{proposition}[Finite-sample lower bounds]\label{prop:finite-sample-bound}
If $\|\nabla\psi_\theta\|_\infty\le L$, then the loss \eqref{eq:ED-loss-unsq-final} satisfies
\[
\mathcal L_{\mathrm{ED}}(\theta)
\ge C_{\rm data}
-\frac{L}{N_t}W_1(\hat\rho^0,\hat\rho^{N_t}),
\]
where $W_1$ is the $1$-Wasserstein distance and $C_{\rm data}=\frac{\varepsilon}{N_t}\bigl(\E_{\hat\rho^{N_t}}[\log\hat\rho^{N_t}_h]-\E_{\hat\rho^0}[\log\hat\rho^0_h]\bigr)$ is the entropy increment, which does not depend on $\theta$. If, in addition, $\Delta\psi_\theta\le M$ on $\R^d$, then the score-free ED loss \eqref{eq:score-free-discrete} satisfies
\[
\mathcal L_{\mathrm{ED}}^{\mathrm{sf}}(\theta)
\ge-\frac{L}{N_t}W_1(\hat\rho^0,\hat\rho^{N_t})
-\varepsilon M\Delta t.
\]
\end{proposition}

\begin{proof}
The energy increments telescope, and since $\psi_\theta$ is $L$-Lipschitz, Kantorovich--Rubinstein duality \cite{villani2009optimal} gives $\E_{\hat\rho^{N_t}}[\psi_\theta]-\E_{\hat\rho^0}[\psi_\theta]\ge-L\,W_1(\hat\rho^0,\hat\rho^{N_t})$. The bounds follow from the nonnegativity of the quadratic terms and, for the score-free ED loss, from the upper bound on $\Delta\psi_\theta$.
\end{proof}

The squared ED loss of \cite{lu2026structure} provides a different
mechanism for controlling the empirical variational problem. By
penalizing the magnitude of the energy--dissipation residual, it
prevents the escape along which the ED loss tends to $-\infty$, even
when the sampled dissipation fails to control the endpoint increment.
Let $C_v=\frac{\Delta t}{2N_t}\sum_{n}\E_{\hat\rho^n}[|\vhat^n|^2]$ be the averaged velocity term, which does not depend on $\theta$. If the dual dissipation is discretized by the same rule in both losses, the interval residuals in \eqref{eq:ED-loss-squared} have mean $\mathcal L_{\mathrm{ED}}(\theta)+C_v$, with $\mathcal L_{\mathrm{ED}}$ as in \eqref{eq:ED-loss-unsq-final}, and Jensen's inequality gives
\begin{equation}\label{eq:squared-controls-unsquared}
\mathcal L_{\mathrm{ED}}^{\mathrm{sq}}(\theta)\ge\bigl(\mathcal L_{\mathrm{ED}}(\theta)+C_v\bigr)^2 .
\end{equation}
Hence, along any sequence of candidates with
$\mathcal L_{\mathrm{ED}}\to-\infty$, such as those of
Proposition~\ref{prop:tanh-unbounded}(i), which exploit the gaps
between the sampled positions, the squared ED loss tends to $+\infty$.
This explains why the square, which is redundant for nonnegativity at
the continuum level, where the Fenchel--Young inequality already makes
the energy--dissipation residual nonnegative, has an independent role
at the empirical level. 

For nonlinear parameterizations, boundedness from below alone does not guarantee the existence of empirical minimizers. Attainment of the infimum can be established through compactness of minimizing sequences and lower semicontinuity of the loss. For a neural network with a fixed architecture and sufficiently smooth activation functions, restricting the parameters to a compact set provides a simple sufficient condition. The accuracy of the resulting minimizers remains a question of consistency and stability.

\section{Numerical Experiments}\label{sec:numerics}
In this section, we investigate the finite-sample behavior of the proposed ED losses, primarily using neural-network parameterizations of the unknown potentials and interaction kernels. We compare them with direct velocity matching \cite{terpin2024learning}, the squared ED loss of our previous work \cite{lu2026structure}, and a weak-form PDE loss \cite{messenger2022wsindy}.

Unless otherwise specified, the data are $K+1$ snapshots of $N$ particles at $t^n=n\tau$, $n=0,\ldots,K$, on $[0,T]$ with $T=K\tau$, simulated by the Euler--Maruyama method with step $\tau$; correspondences across snapshots are not used. The ED losses use the trapezoidal rule for the dual dissipation, while the velocity term of the squared ED loss keeps the interval value $\tfrac12\E_{\hat\rho^n}[|\vhat^n|^2]$ of the OT velocity of Section~\ref{sec:velocity-level} and the velocity-matching loss keeps the left-endpoint form \eqref{eq:vel_discrete}. Each interval residual is divided by $\tau$, so the reported losses are $\mathcal L_{\mathrm{ED}}/\tau$, $\mathcal L_{\mathrm{ED}}^{\mathrm{sf}}/\tau$, and $\mathcal L_{\mathrm{ED}}^{\mathrm{sq}}/\tau^2$. The potentials are approximated by one-hidden-layer $\tanh$ neural networks unless otherwise noted, and trained using Adam for $1500$ steps with learning rate $5\times10^{-3}$. Densities and scores are estimated by Gaussian KDE and velocities by entropic OT when needed. Since the potential is determined only up to an additive
constant (Proposition~\ref{prop:population-landscape}), we evaluate the recovery error after
least-squares alignment of $\psi_\theta$ with $\psitrue$,
by subtracting
$c^\ast=\sum_j w_j(\psi_\theta(\x_j)-\psitrue(\x_j))$,
where $\{\x_j\}$ is the evaluation grid and
$\sum_j w_j=1$.
The weights are uniform for one-dimensional potentials
and proportional to a KDE of all observed positions
for two-dimensional external potentials.
We report root-mean-square errors (RMSEs) over the
stated evaluation regions.
For visualization, the potentials are individually
shifted to have minimum zero unless otherwise specified.

\subsection{One-dimensional case}\label{sec:numerics-1d}

We begin with the double-well potential considered in
the motivating example (Figure~\ref{fig:motivating_example}),
using the same experimental settings, except that the
squared ED and weak-form losses now use trapezoidal
quadrature. We consider ten data sets for each of two
sample sizes, $N=100$ and $N=1000$, with the first data
set for $N=1000$ taken from the motivating example.
All five losses use the same network initialization.

\begin{figure}[!htbp]
\centering
\begin{minipage}[c]{0.45\linewidth}\centering
\includegraphics[width=\linewidth]{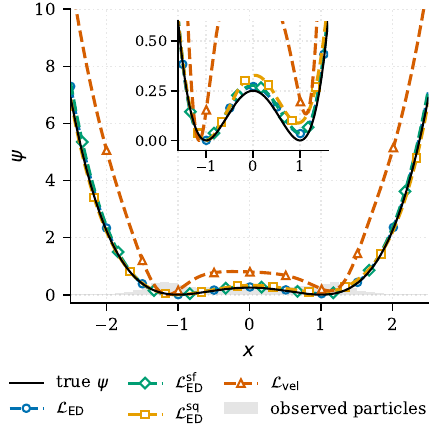}
\end{minipage}\hfill
\begin{minipage}[c]{0.52\linewidth}\centering
\small\renewcommand{\arraystretch}{1.15}
\begin{tabular}{@{}lcc@{}}
\toprule
 & \multicolumn{2}{c}{potential RMSE} \\
\cmidrule(l){2-3}
Loss & $N=100$ & $N=1000$ \\
\midrule
$\mathcal L_{\mathrm{vel}}$ & $1.356\pm0.167$ & $1.265\pm0.048$ \\
$\mathcal L^{\mathrm{weak}}_{\rm PDE}$ & $0.253\pm0.093$ & $0.081\pm0.037$ \\
$\mathcal L_{\mathrm{ED}}^{\mathrm{sq}}$ & $0.152\pm0.050$ & $0.073\pm0.034$ \\
$\mathcal L_{\mathrm{ED}}$ & $0.164\pm0.045$ & $0.061\pm0.024$ \\
$\mathcal L_{\mathrm{ED}}^{\mathrm{sf}}$ & $0.191\pm0.059$ & $0.082\pm0.026$ \\
\bottomrule
\end{tabular}
\end{minipage}%
\caption{Left: potentials learned from the snapshots of Figure~\ref{fig:motivating_example} ($N=1000$ particles); the inset enlarges the wells and the barrier. Right: potential RMSE on a $400$-point grid on $[-2.5,2.5]$, mean $\pm$ standard deviation over ten data sets at each sample size.}
\label{fig:main_potential}
\end{figure}

Figure~\ref{fig:main_potential} shows the learned
potentials for a representative data set and the
recovery errors over ten data sets at each sample size.
All three ED losses recover the double-well potential
accurately, whereas direct velocity matching
overestimates the barrier and the outer slopes.
Increasing the sample size improves the accuracy of
both the ED losses and the weak-form loss.
The squared ED loss gives the smallest mean error for
$N=100$, while the ED loss gives the smallest mean
error for $N=1000$. Despite the errors in the
reconstructed score shown in
Figure~\ref{fig:motivating_example}, the ED loss
performs comparably to its score-free variant and
requires only first derivatives of the candidate
potential.

\subsubsection{Effects of numerical parameters and temporal quadrature} 

\begin{figure}[!htbp]
\centering
\includegraphics[width=\linewidth]{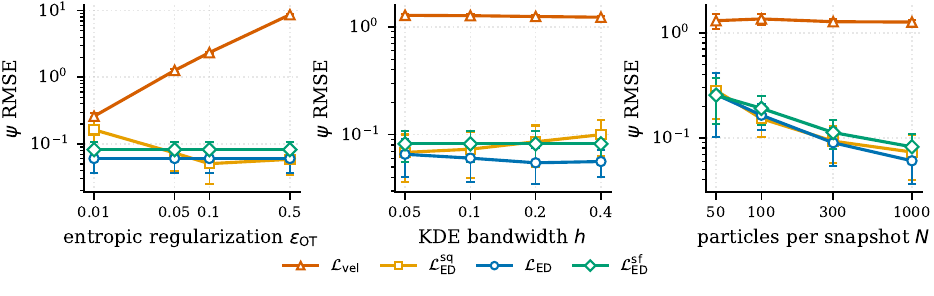}%
\caption{Potential RMSE of the four losses, mean $\pm$ standard deviation over ten data sets, as the OT regularization (left), the KDE bandwidth (middle), and the sample size (right) vary around the setting of Figure~\ref{fig:motivating_example}.}
\label{fig:bias_sweep}
\end{figure}

To investigate how the reconstruction errors in
\eqref{eq:gradient-perturbations} affect potential
recovery, we vary the OT regularization, the KDE
bandwidth, and the sample size around the setting
of the motivating example. As shown in Figure~\ref{fig:bias_sweep}, direct velocity matching is highly sensitive to the OT regularization, whereas the squared ED loss is much less sensitive despite also requiring velocity reconstruction, as discussed in Remark~\ref{rem:squared-gradient}. Varying the KDE bandwidth has little effect on direct velocity matching, suggesting that velocity reconstruction is its dominant source of error. The ED losses are also relatively insensitive to the KDE bandwidth, consistent
with the analysis in Section~\ref{sec:landscape-discretization}. Increasing the sample size improves the accuracy of all three ED losses, while the error of direct velocity matching remains nearly unchanged, suggesting that increasing the number of particles alone does not resolve the errors in OT velocity reconstruction. Overall, the three ED losses achieve comparable recovery accuracy over the range of numerical parameters and sample sizes tested.

To examine the effect of temporal quadrature independently
of representation and optimization errors, we parameterize
the potential as $\psi_\theta(x)=\sum_{j=1}^4\theta_j x^j$.
Since the true potential belongs to this hypothesis class,
we compute the minimizers of the three quadratic losses
\eqref{eq:normalized-objectives} directly from their normal
equations. With the left-endpoint rule, the three losses
have the same Hessian (Proposition~\ref{prop:empirical-landscape}),
and the potential RMSEs, averaged over the ten data sets with $N=1000$, are $1.043$, $0.189$, and $0.172$
for the velocity-matching, ED, and score-free ED losses,
respectively. Using the trapezoidal rule for the two
unsquared ED losses reduces their errors to $0.116$
and $0.137$, respectively. Motivated by this observation, we use the trapezoidal rule for the ED losses
throughout this and the subsequent subsections.

\subsubsection{Stability under extended training}\label{sec:numerics-stability}

As discussed in Section~\ref{sec:empirical-boundedness}, the empirical unsquared ED losses can lack a lower bound, whereas the squared ED loss controls the ED loss through \eqref{eq:squared-controls-unsquared}. To examine the consequences for recovery, we extend training to $20000$ steps on the ten double-well data sets at each sample size.

\begin{figure}[!h]
\centering
\includegraphics[width= 0.9 \linewidth]{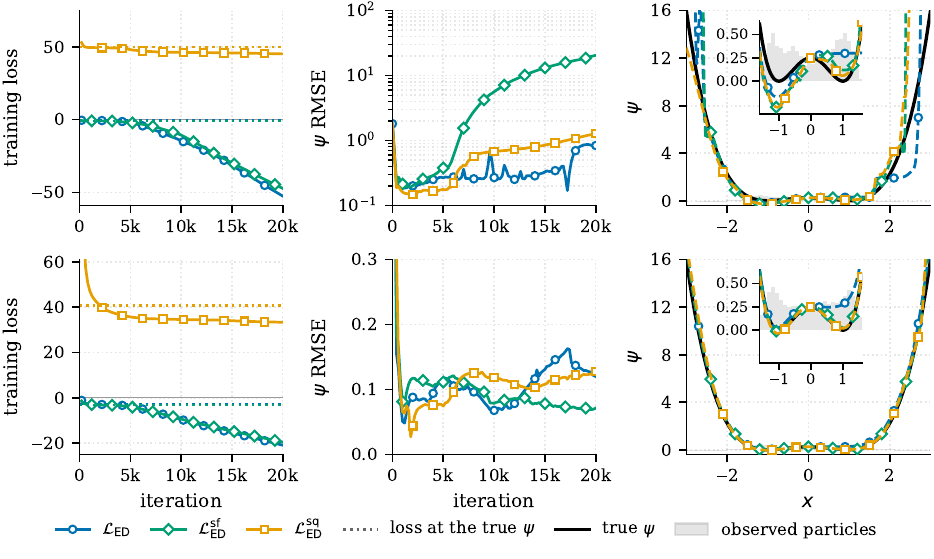}%
\caption{Extended training for $20000$ steps on the first double-well data set with $N=100$ (top) and $N=1000$ (bottom). Left: training losses; dotted lines mark their values at $\psitrue$. Middle: potential RMSE on $[-2.5,2.5]$, on a logarithmic axis in the top row and a linear axis in the bottom row. Right: potentials after $20000$ steps, each shifted to agree with $\psitrue$ at $x=0$, with the histogram of all observed positions (gray) and insets enlarging the wells and the barrier.}
\label{fig:stability}
\end{figure}

Figure~\ref{fig:stability} illustrates the finite-sample
instability discussed in
Section~\ref{sec:empirical-boundedness}.
All three ED losses recover the potential accurately
during the initial stage of training.
For $N=100$, continued minimization of the two unsquared
ED losses can substantially degrade potential recovery,
particularly in regions with few observed particles.
The squared ED loss is more robust under extended
training, although its recovery error can also increase.
Over the ten data sets, the final RMSEs are
$2.1\pm3.7$, $3.5\pm6.3$, and $0.57\pm0.45$
for the ED, score-free ED, and squared ED losses,
respectively. These results illustrate the advantage
of the squared formulation discussed in
Section~\ref{sec:empirical-boundedness}.

For $N=1000$, all three losses maintain relatively small
recovery errors despite the continued decrease of the
two unsquared losses. This suggests that increasing the
number of particles provides stronger constraints on the
learned potential, especially in regions well covered
by the data.
In practice, observations from multiple initial
distributions can further improve the data coverage,
as in our previous work \cite{lu2026structure}.
Early stopping can also help mitigate the finite-sample
instability. In addition, appropriate regularization
may restore the boundedness from below of the unsquared empirical
losses and improve the stability of potential recovery.
We will explore this direction in future work.

\subsubsection{Limitations of the score-free formulation}\label{sec:numerics-scorefree} 
As discussed in Section~\ref{sec:landscape-discretization},
the score-free reformulation replaces the score reconstruction
error by the error of the integration-by-parts identity in
\eqref{eq:gradient-perturbations}. Its numerical implementation
also requires sufficient regularity of the candidate potential.

\begin{figure}[!h]
\centering
\includegraphics[width=\linewidth]{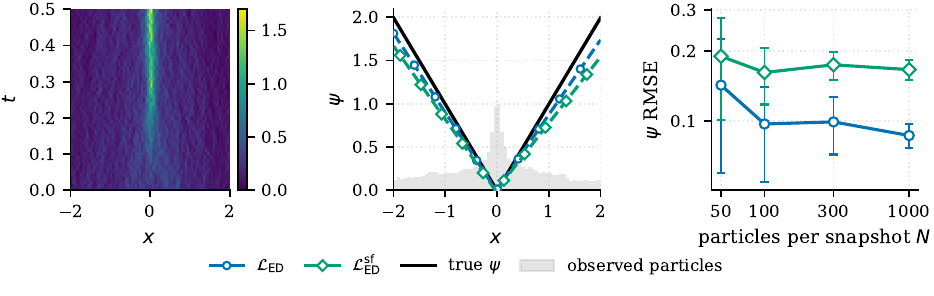}%
\caption{Left: space--time density of the first data set with $N=1000$. Middle: potentials learned on this data set and the histogram of observed positions (gray). Right: potential RMSE on $[-2.5,2.5]$ as a function of $N$, mean $\pm$ standard deviation over ten data sets.}
\label{fig:kink-relu}
\end{figure}

To illustrate the importance of this regularity, we consider
learning $\psitrue(x)=|x|$ using ReLU networks of width $32$,
with $K=50$, $\tau=0.01$, $\varepsilon=0.1$, initial positions
from $\mathcal N(0,1.5^2)$, and KDE bandwidth $h=0.1$.
Although these networks can represent $|x|$ exactly,
automatic differentiation gives a vanishing second derivative
almost everywhere and misses the singular contribution
$2\delta_0$. The pointwise evaluation of the score-free loss
therefore omits part of the diffusion term. The ED loss,
which involves only first derivatives of the candidate
potential, avoids this difficulty. Figure~\ref{fig:kink-relu} shows that the score-free loss recovers the V-shape but underestimates its slope, whereas the ED loss is more accurate. For the family $\psi_c=c|x|$, omitting the singular term gives the continuous-time loss per unit time $\tfrac12c^2+c\,\frac{\E|X_T|-\E|X_0|}{T}.$
Tanaka's formula yields $(\E|X_T|-\E|X_0|)/T=-1+2\varepsilon\bar\rho(0)$, where $\bar\rho(0)$ is the time-averaged density at the kink. The minimizer is therefore $c=1-2\varepsilon\bar\rho(0)<1$; restoring the contribution $-2\varepsilon c\bar\rho(0)$ recovers the correct slope $1$. This bias comes from the omitted singular part of the distributional Laplacian and therefore persists even with exact spatial and temporal quadrature, explaining
why increasing the sample size does not eliminate it
in this example.

\subsection{Two-dimensional case}\label{sec:numerics-2d}
Next, we consider learning the Styblinski--Tang landscape \cite{styblinski1990experiments} $\psitrue(x,y)=\tfrac12(x^4-16x^2+5x+y^4-16y^2+5y)$,
with initial positions from $\mathcal N(0,4I_2)$. Its four wells lie at three distinct energy levels, the two mixed wells being equally deep. We use $N=1000$, $\varepsilon=0.1$, $K=50$ with $\tau=0.005$ ($T=0.25$), and a width-$64$ network. The KDE score uses $h=0.1$. 

\begin{figure}[!h]
\centering
\begin{minipage}[c]{0.62\linewidth}\centering
\includegraphics[width=\linewidth]{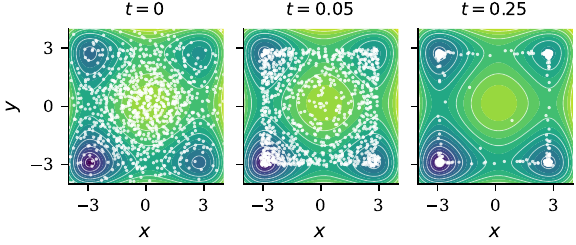}
\end{minipage}\hfill
\begin{minipage}[c]{0.34\linewidth}\centering
\small\renewcommand{\arraystretch}{1.15}
\begin{tabular}{@{}lc@{}}
\toprule
Loss & Relative error \\
\midrule
$\mathcal L_{\mathrm{vel}}$ & $0.167\pm0.004$ \\
$\mathcal L^{\mathrm{weak}}_{\rm PDE}$ & $0.104\pm0.018$ \\
$\mathcal L_{\mathrm{ED}}^{\mathrm{sq}}$ & $0.079\pm0.044$ \\
$\mathcal L_{\mathrm{ED}}$ & $0.021\pm0.003$ \\
$\mathcal L_{\mathrm{ED}}^{\mathrm{sf}}$ & $0.024\pm0.004$ \\
\bottomrule
\end{tabular}
\end{minipage}

\smallskip
\includegraphics[width=\linewidth]{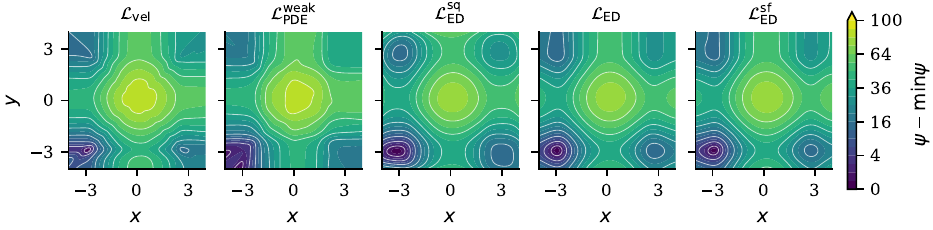}%
\caption{Top: snapshots at $t=0$, $0.05$, and $0.25$ over the true potential, and relative potential errors of the five losses, mean $\pm$ standard deviation over ten data sets. Bottom: velocity-matching, weak-form, squared ED, ED, and score-free ED reconstructions on the first data set, with the color scale and the quadratically spaced contour levels of the top row.}
\label{fig:2d-multimodal}
\end{figure}

As the particles evolve, they concentrate near the four wells, and only about $5\%$ of all observed positions lie outside $[-3,3]^2$. To assess the recovery in the region covered by the data, we evaluate the errors on a $100\times100$ grid on $[-3,3]^2$, with weights given by a KDE of all observed positions using bandwidth $0.2$. The relative error is the weighted RMSE after constant alignment divided by the weighted standard deviation of the true potential. As baselines, we consider the weak-form loss \eqref{eq:pde_weak} and velocity matching. The weak-form loss, with the trapezoidal rule in time, uses the radial test functions $\varphi_{c,a}(x)=(1-|x-c|^2/a^2)_+^4$, the two-dimensional version of those in Figure~\ref{fig:motivating_example}, with centers $c$ on a uniform $16\times16$ grid over the bounding box of the observed positions and radius $a=2d_c$, where $d_c$ is the center spacing. Velocity matching uses OT velocities with $\varepsilon_{\rm OT}=0.05$ and $10^4$ Sinkhorn iterations.

Figure~\ref{fig:2d-multimodal} shows that the two unsquared ED losses recover the potential landscape accurately in the region covered by the observed particles, with substantially smaller errors than the other three losses. As in the double-well example, eliminating score estimation does not lead to a noticeable improvement in accuracy. Outside $[-3,3]^2$, the learned potentials can deviate from the true potential, since the data provide little information about the energy landscape there. This is consistent with the role of the occupation density discussed in Section~\ref{sec:landscape-population}.

\subsection{Learning a nonlocal interaction kernel}\label{sec:numerics-kernel}

We next consider learning the interaction kernel $W$ in a
system of interacting particles governed by
\begin{equation}\label{eq:mv-sde}
\dd X_i=\Bigl[-\nabla\psi(X_i)
-\frac1N\sum_{j=1}^N\nabla W(X_i-X_j)\Bigr]\dd t
+\sqrt{2\varepsilon}\,\dd W_i.
\end{equation}
We assume that the interaction kernel satisfies
$W(x-y)=W(y-x)$ and impose the same symmetry on
the candidate kernel $W_\theta$. Formally, as $N\to\infty$, the microscopic
system \eqref{eq:mv-sde} is described by its mean-field limit, a
McKean--Vlasov equation for the particle density $\rho$. For the
candidate kernel, the free energy of this macroscopic model is
\[
\mathcal F_\theta[\rho]=\int\psi\rho\,\dd x
+\varepsilon\int\rho\log\rho\,\dd x
+\tfrac12\iint W_\theta(x-y)\rho(x)\rho(y)\,\dd x\,\dd y.
\]

The ED loss and its score-free variant introduced for
external potentials can be applied directly to this
problem. The recovery of the interaction kernel is more challenging
than that of an external potential because the dynamics
depend on the kernel only through the convolution
$\nabla W*\rho$. The density evolves under the
time-dependent effective potential $U=\psi+W*\rho$.
Even if the effective potential is accurately recovered,
determining the interaction kernel requires solving
an additional deconvolution problem, $\nabla W_\theta*\rho(\cdot,t) =\nabla U(\cdot,t)-\nabla\psi$.
The identifiability and stability of this inverse problem
depend on the observed density distributions.
In particular, components of the interaction kernel
that are weakly reflected in the convolution with the
observed densities are difficult to recover.
Observations covering a wider range of particle
configurations and pair distances can provide additional
information about the kernel and improve its recovery
at different spatial scales. Related identifiability questions
have been studied for finite-particle systems
\cite{lu2022learning,li2021identifiability} and their
mean-field equations \cite{carrillo2025nonlocal,lang2023identifiability}.
In this subsection, we use multiple independent particle systems
to improve the sampling of pair differences.

We consider the regularized Keller--Segel kernel
\[
W(z)=\frac{\chi}{4\pi}\log(|z|^2+\delta^2),
\]
with $\psi=0$, $\chi\in\{1,2,4\}$, and $\delta=0.01$.
The different values of $\chi$ produce different degrees
of particle aggregation, allowing us to examine the
recovery of the near-field interaction under different
pair-distance distributions. Each data set consists of $M=10$ independent systems
of $N=50$ particles initialized uniformly on $[0,1]^2$,
with $\varepsilon=0.01$, $K=20$, and $\tau=0.01$.
Each observation interval is simulated using $100$
Euler--Maruyama steps of length $10^{-4}$,
as in \cite{chen2026keller}.
We parameterize the interaction kernel by a radial
network $W_\theta(z)=f_\theta(\log(|z|^2+r_0^2)),$
with width $32$ and $r_0=10^{-3}$.
The networks are trained for $500$ steps, and the ED
loss uses a KDE score with Scott's bandwidth. Within each system, the empirical losses are derived from
the discrete interaction energy
$E_\theta^N(X)=\frac1{2N^2}\sum_{i\ne j}W_\theta(X_i-X_j)$ of the particle positions $X=(X_1,\dots,X_N)$.
The interaction contribution to the chemical-potential
gradient at $X_i$ is $N\nabla_{X_i}E_\theta^N=\frac1N\sum_{j\ne i}\nabla W_\theta(X_i-X_j)$,
and the Laplacian enters the score-free loss through
$-\varepsilon\Delta_XE_\theta^N$, with $\Delta_XE_\theta^N=\frac1{N^2}\sum_{i\ne j}\Delta W_\theta(X_i-X_j)$.
The losses are averaged over the $M$ systems.

For comparison, we also consider the nonlocal weak-form
loss \cite{messenger2022wsindy}.
With $G_\theta^n=\nabla\psi+\nabla W_\theta*\hat\rho^n$,
the residual associated with a time-independent test
function $\varphi$ is
\begin{equation}\label{eq:weak-interaction}
\begin{aligned}
R^n_\varphi(\theta)
&=\frac{\E_{\hat\rho^{n+1}}[\varphi]
-\E_{\hat\rho^{n}}[\varphi]}{\tau}
-\frac{A^n_\varphi(\theta)+A^{n+1}_\varphi(\theta)}{2},
\end{aligned}
\end{equation}
where $A^n_\varphi(\theta) =\E_{\hat\rho^n}
\bigl[-G^n_\theta\cdot\nabla\varphi
+\varepsilon\Delta\varphi\bigr]$.
The loss averages $|R^n_\varphi|^2$ over systems,
observation intervals, and test functions.
We use radial test functions centered on a uniform
$8\times8$ grid over the bounding box of the observed
positions, with radii $a=2d_c$ and $4d_c$, where $d_c$
is the center spacing.
For each $\chi$, we compare the methods on ten
independent data sets, using the same snapshots
and network initialization for all methods.

\begin{figure}[!htbp]
\centering
\includegraphics[width=\linewidth]{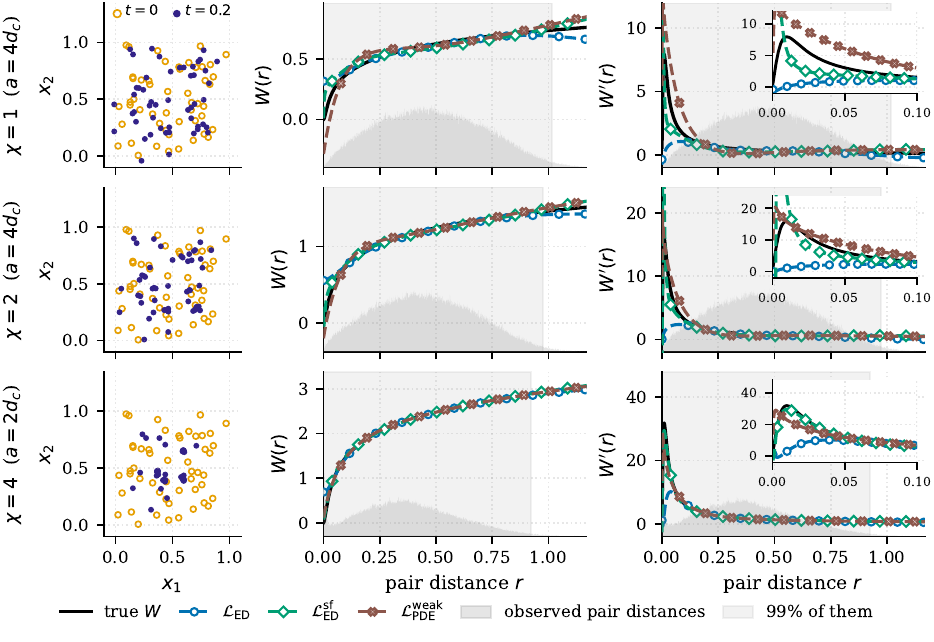}%
\caption{Recovery of the regularized Keller--Segel kernel
for $\chi=1$, $2$, and $4$ (rows), on the first data set
of each.
Left: particle positions of one system at the initial and
final times.
Middle and right: learned kernels, aligned by least squares
on $[0,r_{99}]$, and interaction forces, with the distribution
of observed pair distances (gray), the range $r\le r_{99}$
(light shading), and insets of the near-field forces.
The weak-form result uses the test-function radius
with the smaller mean force error over all pairs in
Table~\ref{tab:kernel}.
For $\chi=1$ and $2$, the score-free near-field spikes
exceed the plotting range.}
\label{fig:kernel}
\end{figure}

Since the accuracy of the interaction kernel alone
may not reflect the accuracy of the corresponding
force at small distances, we evaluate both quantities.
Following \cite{chen2026keller}, we write
$W'(r)=\phi(r)r$ and define the relative squared
force error
\[
\mathrm{Err}_\phi=
\|(\hat\phi-\phi)r\|_{L^2(\nu)}^2 / \|\phi r\|_{L^2(\nu)}^2.
\]
Here $\nu$ is the empirical pair-distance distribution
for the error over all observed pairs.
We also report separate force errors over the near-
and far-field regions, using uniform weights on
the corresponding radial grids.
The kernel RMSE is evaluated on $[0,r_{99}]$ after
least-squares constant alignment, where $r_{99}$
is the $99$th percentile of the observed pair distances.

Figure~\ref{fig:kernel} and Table~\ref{tab:kernel}
show that the three approaches recover the overall
shape of the interaction kernel.
The score-free ED loss gives the smallest mean kernel
RMSE and far-field force error for all three values
of $\chi$. However, the accuracy of the near-field
force depends strongly on the observed pair-distance
distribution.

\begin{table}[!htbp]
\centering
\caption{Kernel RMSE and relative squared force errors
for the regularized Keller--Segel kernel, mean $\pm$
standard deviation over ten independent data sets
for each $\chi$.
The error over all pairs uses the empirical pair-distance
weights on $2000$ bins of $[0,1.5]$.}
\label{tab:kernel}
\small\renewcommand{\arraystretch}{1.15}
\begin{tabular}{@{}clcccc@{}}
\toprule
& & & \multicolumn{3}{c}{Force error $\mathrm{Err}_\phi$} \\
\cmidrule(lr){4-6}
$\chi$ & Loss & $W$ RMSE & All pairs & $r\le5\delta$ & $5\delta<r\le r_{99}$ \\
\midrule
$1$ & $\mathcal L_{\mathrm{ED}}$ & $0.040\pm0.007$ & $0.412\pm0.059$ & $0.788\pm0.079$ & $0.255\pm0.076$ \\
 & $\mathcal L_{\mathrm{ED}}^{\mathrm{sf}}$ & $0.025\pm0.008$ & $2.3\pm2.7$ & $63\pm77$ & $0.078\pm0.060$ \\
 & $\mathcal L^{\mathrm{weak}}_{\rm PDE}$, $a=2d_c$ & $0.108\pm0.032$ & $3.5\pm2.1$ & $18\pm12$ & $1.3\pm0.7$ \\
 & $\mathcal L^{\mathrm{weak}}_{\rm PDE}$, $a=4d_c$ & $0.061\pm0.039$ & $0.869\pm1.324$ & $1.6\pm2.7$ & $0.704\pm0.797$ \\
\midrule
$2$ & $\mathcal L_{\mathrm{ED}}$ & $0.065\pm0.008$ & $0.417\pm0.029$ & $0.763\pm0.041$ & $0.117\pm0.019$ \\
 & $\mathcal L_{\mathrm{ED}}^{\mathrm{sf}}$ & $0.022\pm0.008$ & $0.546\pm0.666$ & $14\pm22$ & $0.017\pm0.010$ \\
 & $\mathcal L^{\mathrm{weak}}_{\rm PDE}$, $a=2d_c$ & $0.060\pm0.028$ & $0.592\pm0.536$ & $3.2\pm3.4$ & $0.113\pm0.072$ \\
 & $\mathcal L^{\mathrm{weak}}_{\rm PDE}$, $a=4d_c$ & $0.055\pm0.026$ & $0.342\pm0.500$ & $1.1\pm2.2$ & $0.128\pm0.081$ \\
\midrule
$4$ & $\mathcal L_{\mathrm{ED}}$ & $0.069\pm0.006$ & $0.593\pm0.021$ & $0.538\pm0.043$ & $0.006\pm0.001$ \\
 & $\mathcal L_{\mathrm{ED}}^{\mathrm{sf}}$ & $0.014\pm0.004$ & $0.035\pm0.039$ & $0.043\pm0.051$ & $0.003\pm0.001$ \\
 & $\mathcal L^{\mathrm{weak}}_{\rm PDE}$, $a=2d_c$ & $0.024\pm0.005$ & $0.092\pm0.022$ & $0.089\pm0.013$ & $0.006\pm0.003$ \\
 & $\mathcal L^{\mathrm{weak}}_{\rm PDE}$, $a=4d_c$ & $0.030\pm0.011$ & $0.198\pm0.110$ & $0.177\pm0.064$ & $0.005\pm0.003$ \\
\bottomrule
\end{tabular}
\end{table}

As discussed in Section~\ref{sec:landscape-discretization},
the two ED formulations differ in their approximation
of the diffusion contribution, using either the
reconstructed score or the Laplacian of the candidate
kernel. For the regularized Keller--Segel kernel, $\Delta W(r)=\frac{\chi\delta^2}{\pi(r^2+\delta^2)^2},$
which is concentrated at distances of order $\delta$.
The KDE bandwidths, ranging from $0.05$ to $0.17$,
are considerably larger than $\delta=0.01$.
The smoothing introduced by score reconstruction may
contribute to the difficulty of the ED loss in resolving
the near-field force peak. The score-free formulation
avoids this smoothing, while its approximation of the
diffusion contribution depends directly on the sampling
of close particle pairs. For $\chi=4$, stronger particle aggregation improves
the sampling of close pairs, and the score-free loss
successfully recovers the near-field force peak.
For $\chi=1$ and $2$, close pairs are much less frequently
observed, and the score-free reconstructions can develop
large spurious near-field forces. In these cases,
the ED loss gives smaller and less variable near-field
force errors, although it does not accurately resolve
the peak. The weak-form loss is also sensitive to the
choice of test-function radius.
These results illustrate the interplay between the
spatial scales of the interaction, the distribution
of the observed data, and the numerical approximation
of the diffusion contribution.  It is worth mentioning that the score-free formulation involves additional computational effort for nonlocal interactions.
In our implementation, evaluating the Laplacian
at particle pairs makes a score-free training step
roughly three to six times as expensive as an ED step
in this example, compared with about twice
or less in the external-potential examples.

\section{Beyond Fokker--Planck Dynamics}\label{sec:numerics-two-state}

The variational learning principle developed in Section~\ref{sec:ED-principle} also applies to systems with multiple dissipation mechanisms coupled through a common free energy. We illustrate this with a microscopic diffusion--jump system, whose mean-field dynamics are governed by a reaction--diffusion system \cite{mielke2011gradient,wang2020field,liu2021structure} with quadratic transport dissipation and nonquadratic reaction dissipation. Such systems are common in cell biology, where reaction and transport rates often have to be inferred from snapshots of particle positions \cite{bressloff2013stochastic,miles2024inferring}. Under a prescribed dissipation structure, learning the free energy of the macroscopic model enables the identification of the transport drifts and switching rates from unpaired particle snapshots with state labels.

\subsection{Model and variational structure}\label{sec:two-state-model}
Consider $N$ particles, each with a position $X_i\in\mathbb R^d$ and a state $S_i\in\{A,B\}$. Between state changes, the position of each particle follows the overdamped Langevin dynamics of its current state,
\begin{equation}\label{eq:two-state-sde}
\dd X_i=-\nabla\psi_{S_i}(X_i)\,\dd t+\sqrt{2\varepsilon}\,\dd W_i,
\end{equation}
where $\psi_A$ and $\psi_B$ are the potentials of the two states. The states change through the reversible autocatalytic reaction $A+B\rightleftharpoons 2B$, so a particle can change its state only on contact with another particle in state $B$. Particle $i$ switches at the rates
\begin{equation}\label{eq:two-state-switch}
\lambda_{A\to B}(X_i)=k_f(X_i)\,b_\delta(X_i),\qquad
\lambda_{B\to A}(X_i)=k_b(X_i)\,b_\delta(X_i),
\end{equation}
where $b_\delta(X_i)=\frac1N\sum_{j\ne i,\;S_j=B}\varphi_\delta(X_i-X_j)$ is the contact density: the density of the other particles in state $B$ near $X_i$, smoothed by a Gaussian kernel $\varphi_\delta(z)=(2\pi\delta^2)^{-d/2}\exp\bigl(-|z|^2/(2\delta^2)\bigr)$ of width $\delta>0$. The rate functions satisfy detailed balance with respect to the Gibbs weights $e^{-\psi_A/\varepsilon}$ and $e^{-\psi_B/\varepsilon}$, that is, $k_f/k_b=e^{(\psi_A-\psi_B)/\varepsilon}$, and we assume that their geometric mean is a constant, $\sqrt{k_fk_b}=k$. Hence
\begin{equation}\label{eq:two-state-rate-functions}
k_f(x)=k\,e^{(\psi_A(x)-\psi_B(x))/(2\varepsilon)},\qquad
k_b(x)=k\,e^{-(\psi_A(x)-\psi_B(x))/(2\varepsilon)}.
\end{equation}
The two potentials $\psi_A$ and $\psi_B$ are to be learned, while $\varepsilon$, $k$, and $\delta$ are given. This is the inverse problem in which the free energy is identified under a prescribed dissipation. Learning the rate scale $k$ together with the potentials requires the joint identification of the free energy and the dissipation, which will be studied in future work.

Let $a$ and $b$ be the densities of the particles in states $A$ and $B$, normalized so that $\int(a+b)\,\dd x=1$. Formally, in the mean-field limit $N\to\infty$, the contact density approaches $b_\delta=\varphi_\delta*b$, and the macroscopic dynamics of the particle system are described by the reaction--diffusion system for $a$ and $b$
\begin{equation}\label{eq:two-state-pde}
\begin{aligned}
\partial_t a&=\nabla\cdot(\varepsilon\nabla a+a\nabla\psi_A)-b_\delta\,(k_f\,a-k_b\,b),\\
\partial_t b&=\nabla\cdot(\varepsilon\nabla b+b\nabla\psi_B)+b_\delta\,(k_f\,a-k_b\,b).
\end{aligned}
\end{equation}
The reaction term is the law of mass action for $A+B\rightleftharpoons 2B$ with the encounter density $b$ replaced by its local average $b_\delta$; as $\delta\to0$, it reduces to the local law $k_f\,ab-k_b\,b^2$. We keep $\delta>0$ fixed throughout the study. 

The reaction--diffusion system admits a variational structure \cite{mielke2011gradient,wang2020field}. Following \cite{wang2020field,liu2021structure}, we introduce
a reaction trajectory $R(x,t)$, whose time derivative $\dot R$
is the net reaction rate. The kinematics of the coupled
reaction--diffusion system are given by
\begin{equation}\label{eq:two-state-kinematics}
\partial_t a+\nabla\cdot(a{\bm v}_A)=-\dot R,\qquad
\partial_t b+\nabla\cdot(b{\bm v}_B)=\dot R,
\end{equation}
where ${\bm v}_A$ and ${\bm v}_B$ are the transport velocities
of the two species. The free energy is
\begin{equation}\label{eq:two-state-energy}
\mathcal F[a,b]=\int\bigl[
\varepsilon a(\log a-1)+\varepsilon b(\log b-1)
+a\psi_A+b\psi_B\bigr]\,\dd x,
\end{equation}
with the chemical potentials
$\mu_A=\delta\mathcal F/\delta a=\varepsilon\log a+\psi_A$ and
$\mu_B=\delta\mathcal F/\delta b=\varepsilon\log b+\psi_B$. The thermodynamic driving force of the reaction is
$\xi=-\delta\mathcal F/\delta R=\mu_A-\mu_B=\varepsilon\log(a/b)+\psi_A-\psi_B$, which is the
affinity of the reaction $A+B\rightleftharpoons 2B$ \cite{dedonder1936thermodynamic,kondepudi2015modern}. %
As discussed in Section~\ref{sec:SDE-to-FP}, the transport of each species is associated with the
Wasserstein dissipation, which yields
${\bm v}_A=-\nabla\mu_A$ and ${\bm v}_B=-\nabla\mu_B$. For the
reaction, the rate functions
\eqref{eq:two-state-rate-functions} give the relation
between the reaction rate and the affinity,
\begin{equation}\label{eq:two-state-rates}
\dot R=b_\delta(k_fa-k_bb)
=2kb_\delta\sqrt{ab}\,
\sinh\Bigl(\frac{\xi}{2\varepsilon}\Bigr).
\end{equation}
It is generated, through
$\dot R=\delta\Psi^*_{\rm rxn}/\delta\xi$, by a 
dissipation potential
\cite{mielke2014relation,peletier2023cosh}
\begin{equation}\label{eq:two-state-rxn}
\Psi^*_{\rm rxn}(a,b;\xi)
=4k\varepsilon\int b_\delta\sqrt{ab}\,
\Bigl[\cosh\Bigl(\frac{\xi}{2\varepsilon}\Bigr)-1\Bigr]
\,\dd x.
\end{equation}
The corresponding primal dissipation potential, the Legendre
conjugate of $\Psi^*_{\rm rxn}$ with respect to $\xi$, is
$\Psi_{\rm rxn}(a,b;\dot R)
=2\varepsilon\int\bigl[\dot R\,\operatorname{arcsinh}(\dot R/M_\delta)
-\sqrt{\dot R^2+M_\delta^2}+M_\delta\bigr]\dd x$
with $M_\delta=2kb_\delta\sqrt{ab}$, and
\eqref{eq:two-state-rates} is equivalent to the force balance
$\delta\Psi_{\rm rxn}/\delta\dot R=\xi$. Since $\Psi_{\rm rxn}$ is independent of the unknown potentials, the loss function involves only $\Psi^*_{\rm rxn}$.

\begin{remark}[Choice of the reaction dissipation]
\label{rem:two-state-dissipation}
In forward modeling, the law of mass action \eqref{eq:two-state-rates} can be obtained from many choices of the reaction dissipation  \cite{xu2026extended}. For example, the energetic variational formulation of \cite{wang2020field,liu2021structure} takes the rate of energy dissipation $\int\varepsilon\,\dot R\log(1+\dot R/\eta)\,\dd x$, where $\eta=k_b\,b\,b_\delta$ is the backward reaction rate, so that the force balance reads $\xi=\varepsilon\log(1+\dot R/\eta)$. The corresponding dual dissipation potential, $\Psi^*_{\log}(a,b;\xi)=\varepsilon\int\eta\,(e^{\xi/\varepsilon}-1-\xi/\varepsilon)\dd x$, depends on $k_b$, which in the model to be learned is determined by the unknown potentials through \eqref{eq:two-state-rate-functions}. It is therefore not suitable for learning the free energy under a prescribed dissipation, whereas the prefactor $kb_\delta\sqrt{ab}$ in \eqref{eq:two-state-rxn} involves only the observed densities and the known $k$.
\end{remark}

\subsection{Loss functions and identifiability}\label{sec:two-state-objective}
Let $\psi_A^\theta$ and $\psi_B^\theta$ be the candidate potentials, $\mathcal F_\theta$ the free energy \eqref{eq:two-state-energy} with these potentials, and $\mu_S^\theta=\varepsilon\log\rho_S+\psi_S^\theta$ the candidate chemical potentials, where $\rho_A=a$ and $\rho_B=b$. The candidate affinity is $\xi_\theta=\mu_A^\theta-\mu_B^\theta=\varepsilon\log(a/b)+\Delta_\theta$, with $\Delta_\theta=\psi_A^\theta-\psi_B^\theta$. With the transport and reaction dissipation of Section~\ref{sec:two-state-model}, the learning principle \eqref{eq:dual-Rayleighian-learning} on $[0,T]$ gives the population ED loss
\begin{equation}\label{eq:two-state-ed}
J_{\mathrm{ED}}(\theta)
=\mathcal F_\theta[a,b]\big|_{0}^{T}
+\int_0^T\Bigl[\frac12\sum_{S\in\{A,B\}}\int\rho_S|\nabla\mu_S^\theta|^2\,\dd x
+\Psi^*_{\rm rxn}(a,b;\xi_\theta)\Bigr]\dd t.
\end{equation}

To construct the score-free ED loss on labeled particle snapshots, we evaluate the dual
reaction dissipation \eqref{eq:two-state-rxn} at
$\xi_\theta$.
This gives
\[
\begin{aligned}
\Psi^*_{\rm rxn}(a,b;\xi_\theta)
= 2k\varepsilon\int b_\delta
\Bigl[a\,e^{\Delta_\theta/(2\varepsilon)}
+b\,e^{-\Delta_\theta/(2\varepsilon)}\Bigr]\dd x -4k\varepsilon\int b_\delta\sqrt{ab}\,\dd x.
\end{aligned}
\]
The last term is independent of $\theta$ and can be
omitted from the loss. In the transport contribution, the score terms are integrated by parts as in Section~\ref{sec:ED-unsquared}, under periodic conditions or sufficient decay; on a bounded domain, the boundary term $\varepsilon\sum_{S}\int_{\partial\Omega}\rho_S\,\partial_n\psi_S^\theta\,\dd\sigma$ must be retained unless it vanishes. We denote the empirical
average over the $n$th snapshot by
$\hat{\mathbb E}^n[f_S]=\frac1N\sum_{i=1}^N f_{S_i^n}(X_i^n)$ and let $\sigma_A=1$ and $\sigma_B=-1$. Combining the transport and
reaction contributions, we obtain the score-free ED loss
with trapezoidal quadrature:
\begin{equation}\label{eq:two-state-loss}
\begin{aligned}
\mathcal L_{\mathrm{ED}}^{\mathrm{sf}}(\theta)
&=\frac1K\sum_{n=0}^{K-1}\Bigl[
\hat{\mathbb E}^{n+1}[\psi^\theta_S]
-\hat{\mathbb E}^{n}[\psi^\theta_S]
+\frac{\tau}{2}\bigl(D_\theta^n+D_\theta^{n+1}\bigr)
\Bigr],\\
D_\theta^n
&=\hat{\mathbb E}^n\!\left[
\frac12|\nabla\psi^\theta_S|^2
-\varepsilon\Delta \psi^\theta_S
+2k\varepsilon b_\delta
\exp\left(\frac{\sigma_S\Delta_\theta}{2\varepsilon}\right)
\right].
\end{aligned}
\end{equation}
Here, the contact density $b_\delta$ is evaluated at the
particles of each snapshot by the formula below \eqref{eq:two-state-switch}; it is
independent of $\theta$ and needs to be computed only once.
All terms are particle averages, and no reconstruction of
velocities, density derivatives, or scores is required.
The ED loss $\mathcal L_{\mathrm{ED}}$ is obtained, up to additive constants independent of $\theta$, by replacing the transport term $\frac12|\nabla\psi^\theta_S|^2-\varepsilon\Delta\psi^\theta_S$ in $D_\theta^n$ with $\frac12|\nabla\psi_S^\theta+\varepsilon\widehat{\nabla\log\rho_S}|^2$, where the score of each state is estimated from its particles.
Unlike the quadratic transport dissipation, the reaction dissipation makes the loss depend exponentially on the unknown potentials. The self-test construction \cite{wei2026unlabeled,gao2024selftest}, which is formulated for operators that are linear in the unknown and yields quadratic losses, therefore does not extend directly to this system; here the reaction contribution is determined by the dual dissipation potential \eqref{eq:two-state-rxn}.

The transport and reaction contributions constrain different aspects of the unknown free energy: the former involves the gradients of the two potentials, and the latter their difference. The following proposition characterizes the resulting identifiability at the population level.

\begin{proposition}[Identifiability for the two-state system]\label{prop:two-state-identifiability}
Let $(a,b)$ solve the reaction--diffusion system \eqref{eq:two-state-pde} for a fixed $\delta>0$, with $a,b>0$ on a connected spatial domain over $(0,T)$, either $\mathbb R^d$ with sufficient decay of $a$ and $b$ at infinity, a periodic domain, or a bounded domain with no-flux boundary conditions. Assume that the true time-independent potentials $\psi_A$ and $\psi_B$ are admissible and that the chain-rule and integrability assumptions of Proposition~\ref{prop:bregman-gap} hold. Let $J_{\mathrm{ED}}(*)$ and $\xi_*$ be the values of the population ED loss \eqref{eq:two-state-ed} and of the candidate affinity $\xi_\theta$ at the true potentials, and $h_{a,b}(\xi)=4k\varepsilon\, b_\delta\sqrt{ab}\,[\cosh(\xi/(2\varepsilon))-1]$ the integrand of \eqref{eq:two-state-rxn}. Then, with $D_h(u,v)=h(u)-h(v)-h'(v)(u-v)$,
\begin{equation}\label{eq:two-state-bregman}
J_{\mathrm{ED}}(\theta)-J_{\mathrm{ED}}(*)
=\int_0^T\!\!\int\Bigl[\frac12\sum_{S\in\{A,B\}}\rho_S|\nabla(\psi_S^\theta-\psi_S)|^2+D_{h_{a,b}}(\xi_\theta,\xi_*)\Bigr]\dd x\,\dd t.
\end{equation}
Consequently, the minimizers are precisely the admissible pairs $(\psi_A+c,\psi_B+c)$ with one common constant. In particular, for the known $k$, the rate functions $k_f$ and $k_b$ in \eqref{eq:two-state-rate-functions} are identified.
\end{proposition}

\begin{proof}
For the species force $\eta=(\eta_A,\eta_B)$, the dual dissipation potential is $\Psi^*((a,b),\eta)=\frac12\int\sum_S\rho_S|\nabla\eta_S|^2\,\dd x+\int h_{a,b}(\eta_B-\eta_A)\,\dd x$. Apply \eqref{eq:bregman-gap} at $\eta_\theta=(-\mu_A^\theta,-\mu_B^\theta)$. The quadratic terms give the first term in \eqref{eq:two-state-bregman}, since the entropic parts cancel in the force difference. The reaction term gives the second. Both are nonnegative. Because $a,b>0$ and $\varphi_\delta>0$, we have $b_\delta>0$ and $h''_{a,b}(\xi)=(k\,b_\delta\sqrt{ab}/\varepsilon)\cosh(\xi/(2\varepsilon))>0$, so equality requires $\xi_\theta=\xi_*$. The diffusion terms first fix each potential up to a constant on the connected domain; the reaction term then forces the two constants to agree.
\end{proof}

The reaction contribution in \eqref{eq:two-state-bregman} is the Bregman divergence of a cosh function of the affinity, which also appears, as a mixed Bregman divergence, in the Hessian geometry of chemical reaction networks \cite{kobayashi2022hessian}. Under a linear parameterization of the two potentials, both the ED loss and its score-free variant are convex in $\theta$, since the dual dissipation potential is convex in the thermodynamic forces, which are then affine in $\theta$. Identifiability of the population loss does not make the empirical loss bounded below: for a common potential in both states, \eqref{eq:two-state-loss} reduces, up to a constant, to the score-free ED loss on the pooled positions, to which Proposition~\ref{prop:tanh-unbounded}(ii) applies.

\subsection{Numerical results}
We take $\psi_A(x)=x^2/2-\sin^2x$ and $\psi_B(x)=x^2/2+\sin x$, with $\varepsilon=0.5$, $k=5$, and $\delta=0.2$. Their bounded difference gives bounded rate functions in \eqref{eq:two-state-rate-functions}. The $N=1000$ particles start with $500$ in each state, drawn from $\mathcal N(-1,0.6^2)$ for $A$ and $\mathcal N(1,0.6^2)$ for $B$. We observe $K=100$ intervals of length $\tau=0.01$ ($T=1$).

The data are simulated by splitting diffusion and switching, with ten substeps of length $\tau'=10^{-3}$ per observation interval. Each substep combines Euler--Maruyama diffusion with the exact two-state transition kernel for frozen rates, $\mathbb P(A\to B)=(\lambda_{A\to B}/\lambda)(1-e^{-\lambda\tau'})$, where $\lambda=\lambda_{A\to B}+\lambda_{B\to A}$, and analogously for $B\to A$. Each potential is represented by a width-$32$ network, with the common training settings of Section~\ref{sec:numerics}. The ED loss uses a Gaussian KDE of each state's particles with Scott's bandwidth.

\begin{figure}[!htbp]
\centering
\includegraphics[width=\linewidth]{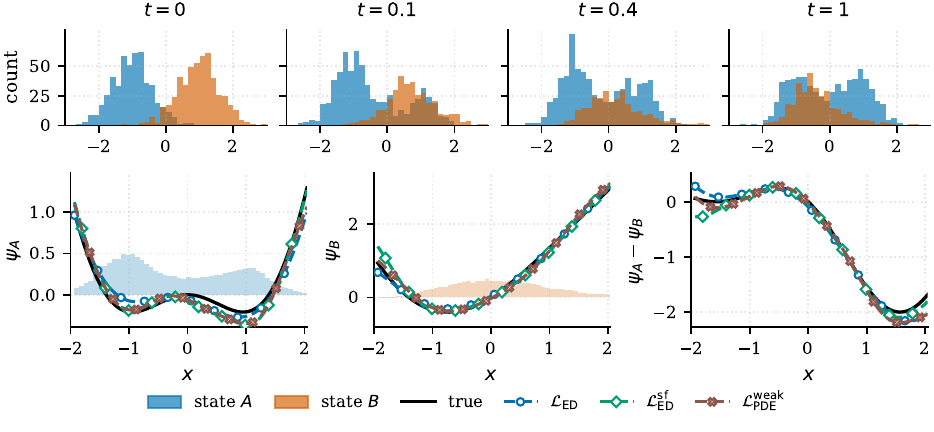}

\smallskip
{\small\renewcommand{\arraystretch}{1.15}
\begin{tabular}{@{}lccccc@{}}
\toprule
 & \multicolumn{5}{c}{RMSE} \\
\cmidrule(l){2-6}
Loss & $\psi_A$ & $\psi_B$ & $\psi_A-\psi_B$ & $\nabla\psi_A$ & $\nabla\psi_B$ \\
\midrule
$\mathcal L_{\mathrm{ED}}$ & $0.087\pm0.023$ & $0.127\pm0.043$ & $0.122\pm0.043$ & $0.278\pm0.045$ & $0.350\pm0.098$ \\
$\mathcal L_{\mathrm{ED}}^{\mathrm{sf}}$ & $0.054\pm0.022$ & $0.089\pm0.022$ & $0.090\pm0.031$ & $0.131\pm0.046$ & $0.230\pm0.084$ \\
$\mathcal L^{\mathrm{weak}}_{\rm PDE}$ & $0.080\pm0.027$ & $0.153\pm0.031$ & $0.138\pm0.043$ & $0.184\pm0.067$ & $0.368\pm0.083$ \\
\bottomrule
\end{tabular}}
\caption{Top: labeled particle histograms at four times. Middle: the two potentials and their difference learned on the first data set. Bottom: RMSEs of the potentials, their difference, and their gradients, mean $\pm$ standard deviation over ten data sets, on $400$ uniform points between the first and $99$th percentiles of observed positions. Each pair of potentials is aligned by one common least-squares constant; the difference and the gradients require no alignment.}
\label{fig:two-state}
\end{figure}

For comparison, we consider the weak-form loss associated
with \eqref{eq:two-state-pde}, using the same parameterization
of the potentials and the detailed-balance rate functions
\eqref{eq:two-state-rate-functions}.
Let
$\hat{\mathbb E}^n_S[f]=\frac1N\sum_{i:\,S_i^n=S}f(X_i^n)$
denote the empirical average for species $S$.
The weak residual $R^n_{S,\varphi}$ is defined as in
\eqref{eq:weak-interaction}, using the species averages
in the temporal increment and
\begin{equation}\label{eq:two-state-weak}
\begin{aligned}
A^n_{S,\varphi}(\theta)
={}&\hat{\mathbb E}^n_S
\bigl[-\nabla\psi_S^\theta\cdot\nabla\varphi
+\varepsilon\Delta\varphi\bigr] -\sigma_S\Bigl(
\hat{\mathbb E}^n_A[b_\delta k_f^\theta\varphi]
-\hat{\mathbb E}^n_B[b_\delta k_b^\theta\varphi]
\Bigr).
\end{aligned}
\end{equation}
The weak-form loss averages
$|R^n_{A,\varphi}|^2+|R^n_{B,\varphi}|^2$
over observation intervals and $16$ test functions
of the same form as those used in
Figure~\ref{fig:motivating_example}, with centers
equispaced over the observed range. The connection between the score-free ED loss and these weak residuals follows from \eqref{eq:ED-first-order}. With $\varphi_j^S=\partial_{\theta_j}\psi_S^\theta$, its first-order condition is
\[
\frac1\tau\frac{\partial\mathcal L_{\mathrm{ED}}^{\mathrm{sf}}}{\partial\theta_j}
=\frac1K\sum_{n=0}^{K-1}\Bigl(R^n_{A,\varphi_j^A}(\theta)+R^n_{B,\varphi_j^B}(\theta)\Bigr)=0.
\]
Thus, the score-free ED loss sums weak residuals against test functions determined by the parameterization, with no need to prescribe a set of test functions, while the weak-form loss penalizes the residuals of each state and interval against a fixed library. Moreover, the squared weak residuals, which depend on $\theta$ through $e^{\pm\Delta_\theta/(2\varepsilon)}$, are in general not convex even under a linear parameterization of the potentials, in contrast to the ED losses.

Figure~\ref{fig:two-state} shows that all three losses recover the two potentials, their gradients, which determine the transport drifts, and their difference, which determines the switching rates through \eqref{eq:two-state-rate-functions}. In this experiment, the score-free ED loss gives the smallest mean errors in all five quantities.

\section{Conclusion}\label{sec:discussion}

In this work, we revisit energy--dissipation-based
learning \cite{lu2024energetic,lu2026structure} from the
perspective of the Fenchel--Young inequality.
The resulting learning principle is a dual counterpart of Onsager's variational principle, providing a framework in which modeling and learning share the same
energy--dissipation structure and thermodynamic consistency is preserved by construction. It identifies the unknown free energy from observed dynamics under a prescribed dissipation structure, leading to an unsquared ED loss without velocity reconstruction and its score-free variant.

We have analyzed the proposed losses from the perspective
of variational approximation.
At the population level, the excess loss relative to
the true free energy is characterized by the Bregman
divergence of the dual dissipation potential.
For Fokker--Planck dynamics, this leads to a best
approximation problem in a space weighted by the occupation
density, revealing the roles of the hypothesis class
and the observed data distribution in potential recovery.
Direct velocity matching, the ED loss, and its score-free
variant define the same population variational problem
but give different empirical approximations.
Eliminating velocity and score reconstruction replaces
the corresponding reconstruction errors by the errors
in approximating the chain rule and integration-by-parts
identities.
For linear parameterizations, our analysis relates the
recovery error to the reconstruction errors averaged
against the basis gradients, the numerical quadrature
errors, and the conditioning of the empirical Gram matrix.

Numerical experiments further demonstrate the different trade-offs among these loss formulations.
Velocity reconstruction can be a dominant source of error
and parameter sensitivity, while score reconstruction
has a relatively small effect on the recovery of the external
potentials considered.
The ED loss therefore offers a favorable balance between
accuracy, regularity requirements, and computational
efficiency.
Its score-free variant can better resolve fine-scale
nonlocal interactions when the relevant scales are
sufficiently sampled, although it requires second
derivatives of the candidate potential and can be
computationally more expensive.
We have also shown that the empirical unsquared ED
losses may be unbounded below over unrestricted
hypothesis classes.
The squared ED loss of \cite{lu2026structure} preserves
a lower bound and can improve the robustness of recovery
under extended training.
Increasing data coverage and using early stopping can
also mitigate finite-sample instabilities.

The learning principle extends naturally to systems with
nonquadratic dissipation, as illustrated by the coupled
diffusion--jump system, to which the quadratic self-test
construction cannot be directly extended.
The transport and reaction mechanisms provide complementary
information about the unknown free energy, constraining
the gradients of the two potentials and their difference,
respectively.
Together, they identify the two potentials up to a
common additive constant and, for a prescribed rate scale,
the switching rates through detailed balance.
In comparison with weak-form learning, the ED formulation
requires no additional choice of test functions and
preserves convexity under a linear parameterization
of the potentials.

Beyond the mean-field systems considered in this work, the
variational framework provides a natural approach to data-driven
coarse-grained modeling \cite{huang2025statistical}, in which the
dissipation mechanism generally has to be identified together with
the free energy.
The full energy--dissipation formulation remains relevant
for more general inverse problems involving unknown
dissipation mechanisms or inertial effects.
When both the free energy and the dissipation mechanism
are unknown, equilibrium and transient data may provide
complementary information, suggesting a two-stage learning
strategy based on the two inverse problems discussed in
Section~\ref{sec:ED-principle}.
Other directions for future work include the development
of regularization to restore boundedness from below of the empirical
losses, their statistical analysis under nonlinear
parameterizations, the stable recovery of nonlocal
interaction kernels from limited observations, and
extensions to systems with coupled dissipative and
non-dissipative dynamics.

\section*{Acknowledgments}
X.~Li is partially supported by the Department of Energy Advanced Scientific Computing Research (ASCR) program under Award Number DE-SC0022276 and by NSF DMS-2118181 and NSF DMS-2410742.
Q.~Tang is partially supported by the Department of Energy Office of Science Early Career Research Program under Award Number DE-SC0026277.
Y.~Wang is partially supported by NSF DMS-2410740.

\section*{Declaration of Generative AI and AI-Assisted
Technologies in the Manuscript Preparation Process}
During the preparation of this work, the authors used ChatGPT and Claude to assist with mathematical analysis, develop code for numerical experiments, and edit the manuscript. After using these tools, the authors reviewed and edited the content as needed and take full responsibility for the content of the published article.

\bibliographystyle{siamunsrt}%
\bibliography{Ref}

\end{document}